\documentclass[11pt]{article}

\usepackage[T1]{fontenc}
\usepackage[utf8]{inputenc}
\usepackage{lmodern}
\usepackage{amsmath,amssymb,amsthm,mathtools}
\usepackage{graphicx,booktabs,array}
\usepackage[margin=1in]{geometry}
\usepackage[expansion=false]{microtype}
\usepackage{enumitem}
\usepackage{subcaption}
\usepackage{algorithm}
\usepackage{algpseudocode}
\usepackage{xcolor}
\usepackage[section]{placeins}
\usepackage[numbers,sort&compress]{natbib}
\usepackage[hidelinks]{hyperref}

\setlist{nosep,leftmargin=*}
\graphicspath{{figures/}}

\newtheorem{theorem}{Theorem}[section]
\newtheorem{proposition}[theorem]{Proposition}
\newtheorem{lemma}[theorem]{Lemma}
\newtheorem{corollary}[theorem]{Corollary}
\theoremstyle{definition}

\theoremstyle{remark}
\newtheorem{remark}[theorem]{Remark}

\newcommand{\eps}{\varepsilon}
\newcommand{\R}{\mathbb R}
\newcommand{\Om}{\Omega}

\newcommand{\dd}{\,\mathrm d}
\newcommand{\norm}[1]{\lVert #1\rVert}
\newcommand{\abs}[1]{\lvert #1\rvert}

\newcommand{\IoU}{\operatorname{IoU}}
\newcommand{\sign}{\operatorname{sign}}

\title{Recovery of Switching Sets from Neural Approximations of Nonsmooth PDEs}
\author{Chuqi Chen\thanks{Corresponding author.
E-mail: \texttt{cchenck@umich.edu}} \qquad Chengxi Li\\[0.6ex]
{\normalsize Department of Mathematics, University of Michigan,
Ann Arbor, MI 48109, USA}}
\date{}

\begin{document}
\maketitle

\begin{abstract}
We study the recovery of solution-dependent switching sets, such as phase regions, rigid plugs, and active-control regions, from neural approximations of nonsmooth partial differential equations. Because a small residual or an accurate field approximation does not alone guarantee an accurate switching set, we derive symmetric-difference error estimates for sign-defined regions and zero plateaus under a margin condition. Combining these estimates with PDE stability, we separate the smoothing bias from the numerical approximation error. For a near-resonant reaction equation, we obtain a first-order expansion of the smoothing error and show numerically that network errors concentrate in the first Dirichlet eigenmode. For Bingham flow, we establish a plug-recovery threshold scaling that accounts for both smoothing and numerical errors, explaining why smoothing-only thresholds fail once numerical error dominates. Numerical experiments further demonstrate how continuation in the smoothing parameter improves switching-set recovery under fixed training budgets, particularly for bang--bang Hamilton--Jacobi--Bellman equations where direct training misses the switching structure entirely.
\end{abstract}


\section{Introduction}
\label{sec:intro}

Many nonlinear partial differential equations (PDEs) involve nonsmooth terms of the form $\phi(g(u))$, where $g(u)$ depends on the unknown solution $u$ or its derivatives and $\phi$ is a nonsmooth function such as $|\cdot|$ or $(\cdot)^+$. We call $g(u)$ the \emph{switching quantity} and refer to regions defined by its sign or by the condition $g(u)=0$ as \emph{switching sets}. Examples include phase regions in reaction equations, rigid plugs in viscoplastic flow, and active-control regions in Hamilton--Jacobi--Bellman (HJB) equations. Recovering these sets is often as important as approximating $u$ itself. However, a small PDE residual or an accurate approximation of $u$ does not guarantee an accurate switching set: in Bingham flow, an accurate velocity field can still have a nonzero shear rate $|\nabla u|$ throughout the plug, leading to substantial errors in the recovered plug region; in HJB equations, a network can attain a small residual while missing the active-control region entirely. What governs switching-set recovery is the accuracy of $g(u)$---linked to the residual or energy via PDE stability---together with how $g(u)$ behaves near zero.

In this paper, we investigate when neural PDE solvers can accurately recover solution-dependent switching sets, and how PDE stability, operator smoothing, and continuation govern this recovery. On the analytical side, we connect standard residual or energy bounds to the error in the switching quantity $g(u)$ via PDE stability, and translate this bound into symmetric-difference estimates for the recovered set using the behavior of $g(u)$ near zero. On the computational side, because nonsmooth terms impede gradient-based optimization of neural networks, we replace $\phi$ with a smooth approximation $\phi_\varepsilon$ ($\varepsilon>0$). While smoothing facilitates training, it introduces a modeling bias that decreases as $\varepsilon \to 0$, whereas the regularized problem becomes progressively harder to solve: near resonance, the linearized reaction operator becomes ill-conditioned, and in bang--bang HJB equations, the smoothed control term loses sensitivity to gradient perturbations whenever the control is inactive. This trade-off motivates continuation in $\varepsilon$, starting from a strongly smoothed problem and tracking the solution along a decreasing sequence of $\varepsilon$ toward the target regime.

\paragraph{Related work.}
Classical solvers for nonsmooth PDEs and variational inequalities \cite{duvaut1976,glowinski1981,glowinski1984} either treat nonsmoothness directly---via augmented Lagrangian methods \cite{glowinski1984}, primal--dual active-set and semismooth Newton schemes \cite{qi1993,hintermuller2002,ito2003,ulbrich2011}, or policy iteration for HJB equations \cite{bokanowski2009}---or replace nonsmooth operators by smooth approximations, as in viscoplastic flow \cite{bercovier1980,papanastasiou1987}, complementarity problems \cite{chen1996,chen1998}, nonsmooth optimization \cite{nesterov2005}, and bang--bang control \cite{bertrand2002}, often paired with continuation \cite{allgower2003,hintermuller2006}. Our set-recovery analysis builds on classical free-boundary and level-set estimates: Brezzi and Caffarelli \cite{brezzi1983} and Nochetto \cite{nochetto1986} combined solution error bounds with nondegeneracy conditions to obtain discrete free-boundary convergence rates and level-set selection rules, while related measure-theoretic margin conditions govern bang--bang control \cite{deckelnick2012} and plug-in level-set estimators \cite{rigollet2009}. Identifying plug regions from regularized viscoplastic solutions via stress or strain-rate contours is likewise a central question in fluid mechanics \cite{frigaard2005,balmforth2014,saramito2017}.

Neural PDE solvers based on collocation, variational energies, weak formulations, or stochastic representations \cite{lagaris1998,sirignano2018,raissi2019,e2018,kharazmi2019,zang2020,han2018,chen2022rfm} have recently been applied to nonsmooth problems including obstacle problems \cite{zhao2022,damircheli2026}, HJB equations \cite{ata2023,kim2025}, total variation flow \cite{grossmann2022}, and Bingham flow \cite{zhang2023bingham}. Existing error analyses for physics-informed neural networks (PINNs) \cite{mishra2023} and the Deep Ritz method \cite{lu2021,muller2021} bound the error of the solution or value function from the residual or energy excess, but do not control the switching set; indeed, the error certificate for parabolic obstacle problems in \cite{damircheli2026} explicitly excludes the free-boundary location. Here, we bridge this gap by propagating errors in $g(u)$ to symmetric-difference bounds on the switching sets.

Finally, training difficulties in neural solvers are closely tied to loss stiffness and operator ill-conditioning \cite{wang2021,krishnapriyan2021,deryck2024}, motivating curriculum learning \cite{bengio2009,krishnapriyan2021} and homotopy continuation for multiple solutions \cite{hompinn2022,hompinn}, singularly perturbed PDEs \cite{chen2025homotopy}, and penalty formulations of obstacle problems \cite{zhao2022}. Unlike prior uses of continuation, we explicitly separate the modeling bias introduced by smoothing from the numerical error of solving the regularized problem, showing how continuation alters the optimization trajectory at a fixed target $\varepsilon$ without changing its smoothing bias.

\paragraph{Main contributions.}
Our contributions span both error analysis and computational studies of switching-set recovery:
\begin{enumerate}[label=(\roman*)]
\item \emph{Error estimates for switching sets.}
We derive symmetric-difference bounds for sign-defined regions and thresholded zero plateaus, yielding explicit convergence rates in measure under a margin condition.

\item \emph{Stability and smoothing error analysis.}
Using PDE stability, we separate smoothing bias from neural approximation error, deriving a first-order smoothing expansion near resonance and a combined smoothing-and-energy threshold scaling for Bingham flow.

\item \emph{Numerical validation of error mechanisms.}
We verify these mechanisms in trained networks: errors concentrate in the first eigenmode near resonance, and reducing the smoothing parameter can degrade Bingham plug recovery when numerical error dominates a smoothing-only threshold.

\item \emph{Effect of continuation on training.}
Under matched optimization budgets, continuation accelerates low-shear recovery in Bingham flow and restores control sensitivity in inactive regions of bang--bang HJB equations, capturing switching structures missed by direct training.
\end{enumerate}

The remainder of the paper is organized as follows. Section~\ref{sec:general} defines the switching sets, establishes general set-recovery estimates, and introduces the operator-smoothing and continuation method. Section~\ref{sec:model_analysis} develops the stability and smoothing error analyses for the reaction and Bingham problems. Section~\ref{sec:results} reports the numerical experiments for these two models and extends the approach to bang--bang control. Section~\ref{sec:conclusion} concludes the paper.
\section{General setting for switching-set recovery}
\label{sec:general}

This section presents the general setting used throughout the paper.
We define the quantity that determines the switching set and derive error
estimates for recovering both sign-defined and plateau sets. We then introduce
the numerical approach. The nonsmooth operator is replaced by a smooth
approximation, the resulting PDE is solved by a neural network, and the
smoothing parameter is decreased by continuation to the target value.

\subsection{Problem setting and switching sets}
\label{sec:problem_setting}

We consider a nonlinear PDE
\begin{equation}
    F_0(u)=0
    \qquad \text{in } \Om,
    \label{eq:general_pde}
\end{equation}
with suitable boundary conditions, or a variational problem
\begin{equation}
    u_0\in\operatorname*{arg\,min}_{v\in\mathcal A} J_0(v),
    \label{eq:general_variational}
\end{equation}
where the nonsmoothness enters through a term of the form $\phi(g(u))$. Here $g(u)$ may depend on the solution or its derivatives, and we refer to $g(u)$ as the \emph{switching quantity}. We denote the solution of the original nonsmooth problem by $u_0$ and set
$
    g_0:=g(u_0).
$ We consider two types of switching sets determined by $g_0$. In the first case, $g_0$ changes sign across a switching interface, and the set of interest is the positive region
\begin{equation}
    S_0:=\{x\in\Om:g_0(x)>0\}.
    \label{eq:sign_set}
\end{equation}
We call $S_0$ a \emph{sign-defined switching set}. For example, when the nonsmooth term is $|u|$, one may take $g(u)=u$, so that $g_0=u_0$ and the positive phase is $\{u_0>0\}$.

In the second case, $g_0$ is nonnegative and vanishes identically on a region of positive measure. The switching set is then the \emph{plateau set}
\begin{equation}
    P_0:=\{x\in\Om:g_0(x)=0\}.
    \label{eq:plateau_set}
\end{equation}
For example, when the nonsmooth term is $|\nabla u|$, one may take $g(u)=|\nabla u|$, so that $g_0=|\nabla u_0|$ and the plateau is the region where $\nabla u_0=0$.

A sign-defined set can be recovered from the sign of the approximate switching quantity. A plateau set generally requires a threshold, because a numerical approximation does not reproduce the zero plateau exactly. Throughout the paper, switching-set errors are measured by the Lebesgue measure of the symmetric difference.

\subsection{Recovery from switching-quantity errors}
\label{sec:recovery}

Let $g_0$ be the exact switching quantity and let $\widehat g$ be an
approximation of $g_0$. It is obtained either from an approximate solution
$\widehat u$ through $\widehat g=g(\widehat u)$ or by a direct approximation
of $g_0$. We assume that the error of $\widehat g$ is bounded in $L^2(\Om)$.

To describe how much of the domain lies near the switching value, we define
the margin functions
\[
    M_{\mathrm s}(t)
    =
    \abs{\{\abs{g_0}\le t\}},
    \qquad
    M_{\mathrm p}(t)
    =
    \abs{\{0<g_0\le t\}},
    \qquad t>0.
\]
Here $M_{\mathrm s}(t)$ measures the size of the region where a sign-defined
switching quantity is close to zero, while $M_{\mathrm p}(t)$ measures the
size of the region immediately outside a zero plateau. For two measurable sets $E$ and $F$, their symmetric difference is
\[
    E\triangle F
    :=
    (E\setminus F)\cup(F\setminus E).
\]
Its measure $\abs{E\triangle F}$ is the size of the region where the two sets
differ.

We now relate the error of the switching quantity to the error of the recovered switching set.
\begin{proposition}
\label{prop:recovery}
Let $g_0,\widehat g\in L^2(\Om)$ satisfy
\begin{equation}
    \norm{\widehat g-g_0}_{L^2(\Om)}^2\le B,
    \label{eq:switching_quantity_error}
\end{equation}
for some $B\ge0$.

\begin{enumerate}[label=(\alph*)]

\item Let
\[
    S_0=\{g_0>0\},
    \qquad
    \widehat S=\{\widehat g>0\}.
\]
Then, for every $a>0$,
\begin{equation}
    \abs{\widehat S\triangle S_0}
    \le
    M_{\mathrm s}(a)+\frac{B}{a^2}.
    \label{eq:recovery_sign}
\end{equation}

\item Suppose $g_0\ge0$ and let
\[
    P_0=\{g_0=0\},
    \qquad
    \widehat P_a=\{\widehat g\le a\}.
\]
Then, for every $a>0$,
\begin{equation}
    \abs{\widehat P_a\triangle P_0}
    \le
    M_{\mathrm p}(2a)+\frac{B}{a^2}.
    \label{eq:recovery_plateau}
\end{equation}

\end{enumerate}
\end{proposition}

\begin{proof}
Let
\[
    e=\abs{\widehat g-g_0}.
\]
By Chebyshev's inequality,
\[
    \abs{\{e>a\}}
    \le
    \frac{B}{a^2}.
\]

For (a), if a point belongs to $\widehat S\triangle S_0$, then
$\widehat g$ and $g_0$ do not have the same strict sign. Hence
$e\ge\abs{g_0}$. Therefore, outside the region $\{\abs{g_0}\le a\}$,
every point in the symmetric difference must satisfy $e>a$, which gives
\eqref{eq:recovery_sign}.

For (b), if a point belongs to $P_0\setminus\widehat P_a$, then
$g_0=0$ and $\widehat g>a$, so $e>a$. If a point belongs to
$\widehat P_a\setminus P_0$, then either $0<g_0\le2a$, or
$g_0>2a$ and $\widehat g\le a$. In the latter case, $e>a$.
This gives \eqref{eq:recovery_plateau}.
\end{proof}

If the margin functions satisfy a power-law bound near zero, the estimates
in Proposition~\ref{prop:recovery} give explicit convergence rates for the
recovered switching sets.

\begin{corollary}
\label{cor:recovery_rate}
Assume the conditions of Proposition~\ref{prop:recovery}, and let
$C,\beta,t_0>0$.

\begin{enumerate}[label=(\alph*)]

\item Suppose
\[
    M_{\mathrm s}(t)\le Ct^\beta,
    \qquad 0<t\le t_0.
\]
If
\[
    B^{1/(\beta+2)}\le t_0,
\]
then
\begin{equation}
    \abs{\widehat S\triangle S_0}
    \le
    (C+1)B^{\beta/(\beta+2)}.
    \label{eq:recovery_sign_rate}
\end{equation}

\item Suppose $g_0\ge0$ and
\[
    M_{\mathrm p}(t)\le Ct^\beta,
    \qquad 0<t\le t_0.
\]
If
\[
    2B^{1/(\beta+2)}\le t_0,
\]
then, with
\[
    a=B^{1/(\beta+2)},
\]
we have
\begin{equation}
    \abs{\widehat P_a\triangle P_0}
    \le
    (2^\beta C+1)B^{\beta/(\beta+2)}.
    \label{eq:recovery_plateau_rate}
\end{equation}

\end{enumerate}
\end{corollary}

\begin{proof}
Choose $a=B^{1/(\beta+2)}$ in
Proposition~\ref{prop:recovery}. Then
$B/a^2=B^{\beta/(\beta+2)}$, while
$M_{\mathrm s}(a)\le C B^{\beta/(\beta+2)}$ and
$M_{\mathrm p}(2a)\le 2^\beta C B^{\beta/(\beta+2)}$.
\end{proof}

Estimates of this type are known for free boundaries. For the obstacle
problem, an error bound for the solution and a nondegeneracy property give
convergence rates for the discrete free boundary, in measure and in distance
\cite{brezzi1983,nochetto1986}. Conditions of the same kind bound the measure
of the set where the switching function is small. They are used to estimate
the error of bang--bang controls \cite{deckelnick2012}. Under the name of
margin conditions, they also give rates for plug-in estimators of level sets
\cite{rigollet2009}. Here we combine such an estimate with stability estimates
for the PDE and apply it to neural approximations.

The same argument applies to an $L^p$ approximation error, with
$B/a^2$ replaced by
$
    a^{-p}\norm{\widehat g-g_0}_{L^p(\Om)}^p.
$
Proposition~\ref{prop:recovery} thus reduces switching-set recovery to an estimate of the error of the switching quantity.

\subsection{Operator smoothing and neural approximation}
\label{sec:smoothing}

We next describe the numerical method used to approximate PDEs with
nonsmooth switching terms. For the absolute value, we use the smooth
approximation
\begin{equation}
    \rho_\varepsilon(s)
    =
    \sqrt{s^2+\varepsilon^2}-\varepsilon,
    \qquad \varepsilon>0,
    \label{eq:smoothing_function}
\end{equation}
with $\rho_0(s)=|s|$. For a vector $p\in\mathbb R^d$, we similarly define
\[
    \rho_\varepsilon(p)
    =
    \sqrt{|p|^2+\varepsilon^2}-\varepsilon.
\]

Replacing the nonsmooth term by $\rho_\varepsilon$ gives a smoothed equation
\begin{equation}
    F_\varepsilon(u)=0,
    \label{eq:smoothed_pde}
\end{equation}
or a smoothed variational problem
\begin{equation}
    u_\varepsilon
    \in
    \operatorname*{arg\,min}_{v\in\mathcal A} J_\varepsilon(v).
    \label{eq:smoothed_variational}
\end{equation}
We denote the exact solution of the smoothed problem by $u_\varepsilon$.
Only the nonsmooth term is regularized; the remaining data, coefficients,
domain, and boundary conditions are unchanged.

For each fixed $\varepsilon$, we approximate $u_\varepsilon$ by a
feed-forward neural network $u_\theta$. A network with $K$ hidden layers
takes the form
\begin{equation}
    u_\theta(x)
    =
    W_{K+1}h_K(x)+b_{K+1},
    \qquad
    h_k(x)
    =
    \sigma\!\left(W_k h_{k-1}(x)+b_k\right),
    \qquad
    h_0(x)=x,
    \label{eq:neural_network}
\end{equation}
where $\sigma$ is the activation function, typically chosen as $\tanh(x)$ or $\sin(x)$, and $\theta=\{W_k,b_k\}_{k=1}^{K+1}$ denotes the network parameters. We write
\[
    \mathcal N
    =
    \{u_\theta:\theta\in\Theta\}
\]
for the corresponding class of trial functions. Boundary conditions are
incorporated into the trial function or imposed in the objective, depending
on the problem.

The network parameters are determined by minimizing either a residual or a
variational objective. For a residual formulation, we use
\begin{equation}
    L_\varepsilon(v)
    =
    \frac12\norm{F_\varepsilon(v)}_Y^2,
    \label{eq:residual_objective}
\end{equation}
while for a variational formulation,
\begin{equation}
    L_\varepsilon(v)
    =
    J_\varepsilon(v).
    \label{eq:variational_objective}
\end{equation}
For a residual formulation, the PDE residual is evaluated at a finite set of collocation points. For a variational formulation, the integrals in $J_\varepsilon$ are approximated by numerical quadrature. In either case, this gives a discrete loss $\widehat L_\varepsilon$, which is minimized with respect to the network parameters $\theta$. We denote the resulting neural approximation by $\widehat u_\varepsilon$.

The smoothing parameter controls how close the smoothed problem is to the
original nonsmooth problem. A small $\varepsilon$ gives a closer
approximation of the nonsmooth operator. A larger $\varepsilon$ gives a
smoother problem that is typically easier to optimize.

\subsection{Smooth operator homotopy}
\label{sec:homotopy}

Because of this trade-off, we do not solve directly at a small target value
$\varepsilon_\star$. We use a predictor--corrector continuation method in the
smoothing parameter.

Starting from an initial value $\varepsilon_0>\varepsilon_\star$, we first
optimize the neural network for the smoothed problem at $\varepsilon_0$.
The smoothing parameter is then decreased approximately geometrically. At
each step, a predictor estimates how the network parameters should change
when $\varepsilon$ is moved from $\varepsilon_k$ to
$\varepsilon_{k+1}$. The predicted parameters are then corrected by
minimizing the discrete loss at the new smoothing level.

More precisely, let $\theta_k$ denote the network parameters at
$\varepsilon_k$. Given a predictor direction $z_k$, we form
\begin{equation}
    \theta_k^{\rm pred}
    =
    \theta_k
    +
    (\varepsilon_{k+1}-\varepsilon_k)z_k.
    \label{eq:predictor_step}
\end{equation}
The predictor is obtained from a linearization of the residual with respect
to the network parameters and the smoothing parameter. Its construction is
described in Appendix~\ref{app:predictor}. Starting from
$\theta_k^{\rm pred}$, a corrector performs a prescribed number of
optimization steps on
$\widehat L_{\varepsilon_{k+1}}$ and returns the corrected parameters
$\theta_{k+1}$.

The step size along the path is controlled by an acceptance criterion based
on the equation and evaluated at the new smoothing level. If the corrected
network passes the criterion, the step is accepted. Otherwise, the change in
$\varepsilon$ is reduced and the predictor--corrector step is repeated. We
use approximately uniform steps in $\log\varepsilon$, so that
\[
    \varepsilon_{k+1}
    =
    \max\{\varepsilon_\star,\varepsilon_k e^{-\Delta}\},
\]
where the log-step $\Delta$ is halved when a proposed step is rejected.

The procedure is summarized in Algorithm~\ref{alg:homotopy}.

\begin{algorithm}[t]
\caption{Smooth operator homotopy}
\label{alg:homotopy}
\begin{algorithmic}[1]
\Require Initial smoothing parameter $\varepsilon_0>\varepsilon_\star$,
network parameters $\theta_0$, corrector $C$, and log-step $\Delta>0$
\State $\theta_0\gets C(\theta_0,\varepsilon_0)$
\State $k\gets0$
\While{$\varepsilon_k>\varepsilon_\star$}
    \State
    $\varepsilon'
    \gets
    \max\{\varepsilon_\star,\varepsilon_k e^{-\Delta}\}$
    \State Compute the predictor direction $z_k$
    \State
    $\theta^{\rm pred}
    \gets
    \theta_k+(\varepsilon'-\varepsilon_k)z_k$
    \State
    $\theta'
    \gets
    C(\theta^{\rm pred},\varepsilon')$
    \If{the acceptance criterion is satisfied}
        \State
        $(\theta_{k+1},\varepsilon_{k+1})
        \gets
        (\theta',\varepsilon')$
        \State $k\gets k+1$
    \Else
        \State $\Delta\gets\Delta/2$
    \EndIf
\EndWhile
\State $\theta_k\gets C(\theta_k,\varepsilon_\star)$
\State \Return $\theta_k$
\end{algorithmic}
\end{algorithm}

The predictor is optional: setting $z_k=0$ gives a corrector-only
continuation method. In either case, the same network is carried along the
smoothing path and corrected at each new value of $\varepsilon$.

For comparison, direct optimization keeps
$\varepsilon=\varepsilon_\star$ throughout the computation. Both methods
therefore target the same smoothed PDE at $\varepsilon_\star$. Homotopy does
not change the smoothing error of the target problem. It only changes the
optimization path that leads to the neural approximation at that target.

\section{Stability and smoothing analysis}
\label{sec:model_analysis}

\begin{figure}[htbp]
    \centering
    \includegraphics[width=\linewidth]{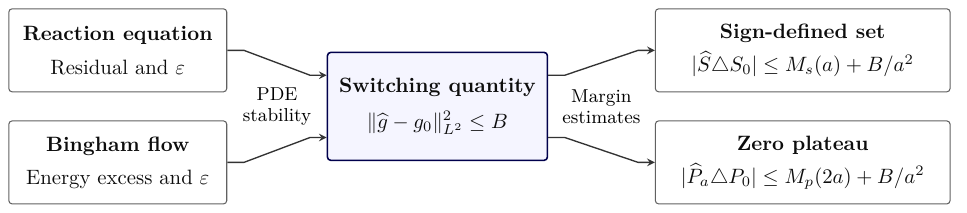}
    \caption{Overview of the error analysis for switching-set recovery.}
    \label{fig:framework}
\end{figure}

We now apply the recovery estimates of Section~\ref{sec:recovery}
to two model problems. As illustrated in Figure~\ref{fig:framework},
the main step is to derive a bound $B$ on the squared $L^2$ error
in the switching quantity. In both cases, we separate the smoothing
error from the numerical error in solving the smoothed problem.

For the reaction equation, the switching quantity is the solution
itself. Following the stability analysis of residual-based methods
\cite{mishra2023}, we estimate the solution error in terms of the
PDE residual and the smoothing parameter. The resulting estimate
shows how the error is amplified near resonance.
For Bingham flow, the switching quantity is the shear rate.
As in the error analysis of the Deep Ritz method
\cite{lu2021,muller2021}, we use the strong convexity of the energy
to control its error.

We first record some basic properties of the smoothing function
$\rho_\eps$, which are used in both analyses.

\begin{lemma}
\label{lem:smoothing}
For $\eps\ge0$ and $p\in\R^d$, let
\[
    \rho_\eps(p)
    =
    \sqrt{\abs{p}^2+\eps^2}-\eps,
    \qquad
    \rho_0(p)=\abs p.
\]
Then the following properties hold.

\begin{enumerate}[label=(\alph*)]

\item For every $p\in\R^d$,
\begin{equation}
    0
    \le
    \abs p-\rho_\eps(p)
    \le
    \eps.
    \label{eq:rho_approximation}
\end{equation}

\item For every $p,q\in\R^d$,
\begin{equation}
    \abs{\rho_\eps(p)-\rho_\eps(q)}
    \le
    \abs{p-q}.
    \label{eq:rho_lipschitz}
\end{equation}

\item If $0\le\eps\le\eta$, then
\begin{equation}
    0
    \le
    \rho_\eps(p)-\rho_\eta(p)
    \le
    \eta-\eps.
    \label{eq:rho_path_bound}
\end{equation}

\item The function $\rho_\eps$ is convex. In the scalar case, for
$\eps>0$,
\begin{equation}
    \rho_\eps''(s)
    =
    \frac{\eps^2}{(s^2+\eps^2)^{3/2}}
    \le
    \frac{1}{\eps}.
    \label{eq:rho_curvature}
\end{equation}

\end{enumerate}
\end{lemma}

\begin{proof}
The approximation bound follows from
\[
    \abs p
    \le
    \sqrt{\abs p^2+\eps^2}
    \le
    \abs p+\eps.
\]
For $\eps>0$,
\[
    \nabla_p\rho_\eps(p)
    =
    \frac{p}{\sqrt{\abs p^2+\eps^2}},
\]
whose norm is at most one. This gives \eqref{eq:rho_lipschitz}; the case
$\eps=0$ follows from the reverse triangle inequality. Moreover,
\[
    \partial_\eps\rho_\eps(p)
    =
    \frac{\eps}{\sqrt{\abs p^2+\eps^2}}-1
    \in[-1,0],
\]
and integration with respect to $\eps$ gives
\eqref{eq:rho_path_bound}. Convexity and
\eqref{eq:rho_curvature} follow by differentiation.
\end{proof}

\subsection{Reaction equation: stability and phase recovery}
\label{sec:reaction}

Let $\Om\subset\R^d$ be a bounded domain, and consider the nonsmooth reaction
equation
\begin{equation}
    -\Delta u_0+\kappa\abs{u_0}=f
    \qquad\text{in }\Om,
    \qquad
    u_0=0
    \qquad\text{on }\partial\Om,
    \label{eq:reaction_nonsmooth}
\end{equation}
where $\kappa>0$ is the reaction coefficient. The switching quantity is the
solution itself, $g(u_0)=u_0$, and the switching set is the positive phase
\[
    S_0=\{x\in\Om:u_0(x)>0\}.
\]
Using the smoothing function $\rho_\eps$ introduced in
Section~\ref{sec:smoothing}, we consider the smoothed problem
\begin{equation}
    -\Delta u_\eps+\kappa\rho_\eps(u_\eps)=f
    \qquad\text{in }\Om,
    \qquad
    u_\eps=0
    \qquad\text{on }\partial\Om.
    \label{eq:reaction}
\end{equation}

\subsubsection{Residual stability and phase recovery}

We first estimate the error introduced by smoothing and then bound the error of an approximate solution in terms of its PDE residual.

\begin{proposition}
\label{prop:near}
Let $\lambda_1$ be the first Dirichlet eigenvalue of $-\Delta$, and assume
$0<\kappa<\lambda_1$ and $f\in H^{-1}(\Om)$. For every $\eps\ge0$,
problem~\eqref{eq:reaction} has a unique weak solution
$u_\eps\in H_0^1(\Om)$. Moreover,
\begin{equation}
    \norm{u_\eps-u_0}_{L^2(\Om)}
    \le
    \frac{\kappa\abs{\Om}^{1/2}}
    {\lambda_1-\kappa}\,\eps.
    \label{eq:reaction_smoothing_error}
\end{equation}
For any $v\in H_0^1(\Om)$ with
\[
    r_\eps(v)
    =
    -\Delta v+\kappa\rho_\eps(v)-f
    \in L^2(\Om),
\]
we have
\begin{equation}
    \norm{v-u_0}_{L^2(\Om)}
    \le
    \frac{
        \norm{r_\eps(v)}_{L^2(\Om)}
        +
        \kappa\abs{\Om}^{1/2}\eps
    }{
        \lambda_1-\kappa
    }.
    \label{eq:reaction_total_error}
\end{equation}
\end{proposition}

The proof is given in Appendix~\ref{app:near_proofs}. The two estimates have different roles. Estimate \eqref{eq:reaction_smoothing_error} bounds the smoothing error, which is $O(\eps)$. Estimate \eqref{eq:reaction_total_error} bounds the total error of an approximate solution $v$ by its smoothed residual. Both contain the factor $(\lambda_1-\kappa)^{-1}$, which becomes large as $\kappa$ approaches $\lambda_1$.

Since the switching quantity is $u_0$, Proposition~\ref{prop:recovery}
gives an estimate for the positive phase. Define
\begin{equation}
    B_\eps(v)
    =
    \left(
        \frac{
            \norm{r_\eps(v)}_{L^2(\Om)}
            +
            \kappa\abs{\Om}^{1/2}\eps
        }{
            \lambda_1-\kappa
        }
    \right)^2.
    \label{eq:reaction_B}
\end{equation}

\begin{corollary}
\label{cor:phase}
Under the assumptions of Proposition~\ref{prop:near}, for every $a>0$,
\begin{equation}
    \abs{\{v>0\}\triangle\{u_0>0\}}
    \le
    M_{\mathrm s}(a)
    +
    \frac{B_\eps(v)}{a^2},
    \label{eq:reaction_phase_error}
\end{equation}
where
\[
    M_{\mathrm s}(a)
    =
    \abs{\{\abs{u_0}\le a\}}.
\]
If
\[
    M_{\mathrm s}(t)\le Ct^\beta,
    \qquad
    0<t\le t_0,
\]
and
\[
    0<B_\eps(v)\le t_0^{\beta+2},
\]
then
\begin{equation}
    \abs{\{v>0\}\triangle\{u_0>0\}}
    \le
    (C+1)B_\eps(v)^{\beta/(\beta+2)}.
    \label{eq:reaction_phase_rate}
\end{equation}
\end{corollary}

\begin{proof}
By Proposition~\ref{prop:near},
\[
    \norm{v-u_0}_{L^2(\Om)}^2
    \le
    B_\eps(v).
\]
The result follows from Proposition~\ref{prop:recovery} and
Corollary~\ref{cor:recovery_rate}.
\end{proof}

The residual and the smoothing error thus control the error of the recovered positive phase as well as the error of the solution.

\subsubsection{Linearized operator and first-order smoothing error}

Proposition~\ref{prop:near} gives a global stability bound based on
$\lambda_1-\kappa$. It is obtained by comparing the reaction operator with
$-\Delta-\kappa$. For a more precise description of the smoothing error of a
given solution, we linearize the reaction operator at $u_0$. This gives
\begin{equation}
    T_0
    =
    -\Delta+\kappa\sign(u_0),
    \label{eq:reaction_linearized}
\end{equation}
with homogeneous Dirichlet boundary conditions. As $\eps\to0^+$, this
linearized operator determines the leading-order smoothing error.

\begin{theorem}
\label{thm:expansion}
Assume the conditions of Proposition~\ref{prop:near} and that
$\{u_0=0\}$ has measure zero. Let $w\in H_0^1(\Om)$ solve
\begin{equation}
    -\Delta w
    +
    \kappa\sign(u_0)w
    =
    \kappa
    \qquad\text{in }\Om,
    \qquad
    w=0
    \qquad\text{on }\partial\Om.
    \label{eq:first_order}
\end{equation}
Equivalently,
\[
    w=T_0^{-1}(\kappa\mathbf 1).
\]
Then
\begin{equation}
    \frac{u_\eps-u_0}{\eps}
    \longrightarrow
    w
    \qquad
    \text{strongly in }H_0^1(\Om)
    \quad\text{as }\eps\to0^+.
    \label{eq:first_order_convergence}
\end{equation}
In particular,
\begin{equation}
    \norm{u_\eps-u_0}_{L^2(\Om)}
    =
    \eps\norm{w}_{L^2(\Om)}
    +
    o(\eps),
    \label{eq:first_order_bias}
\end{equation}
and
\begin{equation}
    \norm{w}_{L^2(\Om)}
    \le
    \frac{\kappa\abs{\Om}^{1/2}}
    {\lambda_{\min}(T_0)}.
    \label{eq:first_order_bound}
\end{equation}
\end{theorem}

The proof is given in Appendix~\ref{app:near_proofs}. The theorem shows that
the first-order smoothing error is controlled by the inverse of the smallest
eigenvalue of $T_0$, rather than directly by
$(\lambda_1-\kappa)^{-1}$. The next result relates these two quantities.

\begin{proposition}
\label{prop:rayleigh}
Assume that $\{u_0=0\}$ has measure zero, and let $\phi_1$ be a first
Dirichlet eigenfunction of $-\Delta$. Then
\begin{equation}
    \lambda_1-\kappa
    \le
    \lambda_{\min}(T_0)
    \le
    \lambda_1-\kappa
    +
    2\kappa
    \frac{
        \displaystyle
        \int_{\{u_0>0\}}\phi_1^2\,\dd x
    }{
        \displaystyle
        \int_\Om\phi_1^2\,\dd x
    }.
    \label{eq:rayleigh}
\end{equation}
\end{proposition}

\begin{proof}
Since $\sign(u_0)\ge-1$, the Rayleigh quotient of $T_0$ is bounded below
by that of $-\Delta-\kappa$, which gives the lower bound. For the upper
bound, write
\[
    \sign(u_0)
    =
    -1+2\chi_{\{u_0>0\}}
\]
almost everywhere and evaluate the Rayleigh quotient of $T_0$ at
$\phi_1$.
\end{proof}

Thus $\lambda_1-\kappa$ is a general lower bound for the local spectral gap,
and the positive phase of $u_0$ can make the smallest eigenvalue larger.
Proposition~\ref{prop:rayleigh} and \eqref{eq:first_order_bound} give
\begin{equation}
    \norm{w}_{L^2(\Om)}
    \le
    \frac{\kappa\abs{\Om}^{1/2}}
    {\lambda_{\min}(T_0)}
    \le
    \frac{\kappa\abs{\Om}^{1/2}}
    {\lambda_1-\kappa}.
    \label{eq:first_order_global_bound}
\end{equation}

\begin{remark}[Role of the shift]
\label{rem:shift}
The right-hand side in \eqref{eq:first_order} comes from the shift
$-\eps$ in
\[
    \rho_\eps(s)=\sqrt{s^2+\eps^2}-\eps.
\]
For the unshifted smoothing $\sqrt{s^2+\eps^2}$, the same argument gives
\[
    \frac{\widetilde u_\eps-u_0}{\eps}
    \longrightarrow
    0
    \qquad
    \text{in }H_0^1(\Om),
\]
so the smoothing error is $o(\eps)$. Thus, the first-order term in the
reaction equation is caused by the shift. For variational problems such as
Bingham flow, the same shift adds only a constant to the energy and does not
change the minimizer.
\end{remark}

\begin{remark}[Modal interpretation]
\label{rem:modal}
Let $(\lambda_j(T_0),\psi_j)$ be the $L^2$-orthonormal eigenpairs of $T_0$.
Then
\begin{equation}
    \norm{w}_{L^2(\Om)}^2
    =
    \kappa^2
    \sum_j
    \frac{
        \abs{\langle\mathbf 1,\psi_j\rangle}^2
    }{
        \lambda_j(T_0)^2
    }.
    \label{eq:modal_bias}
\end{equation}
Hence a mode with a small eigenvalue strongly amplifies the smoothing error
when the constant function $\mathbf 1$ has a large component along it. This
motivates the modal analysis in Section~\ref{sec:near}.
\end{remark}

\subsection{Bingham flow: stability and plug recovery}
\label{sec:bingham_theory}

Let $\mu>0$, $\tau_y>0$, and $f\in H^{-1}(\Om)$. We consider the Bingham
energy
\begin{equation}
    E_0(v)
    =
    \int_\Om
    \left[
        \frac{\mu}{2}\abs{\nabla v}^2
        +
        \tau_y\abs{\nabla v}
    \right]\dd x
    -
    \langle f,v\rangle,
    \qquad
    v\in H_0^1(\Om).
    \label{eq:bingham_nonsmooth}
\end{equation}
Let $u_0$ denote its minimizer. The switching quantity is the shear rate
\[
    g(u_0)=\abs{\nabla u_0},
\]
and the plug region is
\[
    P_0
    =
    \{x\in\Om:\abs{\nabla u_0(x)}=0\}.
\]
Using the smoothing function $\rho_\eps$ introduced in
Section~\ref{sec:smoothing}, we consider the regularized energy
\begin{equation}
    E_\eps(v)
    =
    \int_\Om
    \left[
        \frac{\mu}{2}\abs{\nabla v}^2
        +
        \tau_y\rho_\eps(\nabla v)
    \right]\dd x
    -
    \langle f,v\rangle.
    \label{eq:bingham}
\end{equation}
We denote its minimizer by $u_\eps$.

\subsubsection{Energy stability and smoothing error}

We first show that the Bingham energy controls the $L^2$ error of the
gradient. Strong convexity bounds $\norm{\nabla(v-u_\eps)}_{L^2(\Om)}$ by the
energy excess. A perturbation of the smoothing parameter bounds
$\norm{\nabla(u_\eps-u_0)}_{L^2(\Om)}$. Together, these estimates control
the numerical error and the smoothing error of the switching quantity
$\abs{\nabla u}$.

\begin{proposition}
\label{prop:bingham}
For every $\eps\ge0$, the energy $E_\eps$ has a unique minimizer
$u_\eps$. Moreover,
\begin{equation}
    E_\eps(v)-E_\eps(u_\eps)
    \ge
    \frac{\mu}{2}
    \norm{\nabla(v-u_\eps)}_{L^2(\Om)}^2,
    \qquad
    v\in H_0^1(\Om).
    \label{eq:bingham_strong_convexity}
\end{equation}
If $0\le\eps\le\eta$, then
\begin{equation}
    0
    \le
    E_\eps(v)-E_\eta(v)
    \le
    \tau_y\abs{\Om}(\eta-\eps),
    \qquad
    v\in H_0^1(\Om),
    \label{eq:bingham_energy_path}
\end{equation}
and the exact minimizers satisfy
\begin{equation}
    \norm{\nabla(u_\eps-u_\eta)}_{L^2(\Om)}^2
    \le
    \frac{\tau_y\abs{\Om}}{\mu}
    (\eta-\eps).
    \label{eq:bingham_path}
\end{equation}
\end{proposition}

The proof is given in Appendix~\ref{app:bingham_proofs}. In particular,
\eqref{eq:bingham_path} with the parameters $0$ and $\eps$ gives
\begin{equation}
    \norm{\nabla(u_\eps-u_0)}_{L^2(\Om)}
    \le
    \sqrt{\frac{\tau_y\abs{\Om}}{\mu}\,\eps},
    \label{eq:bingham_smoothing_error}
\end{equation}
so the smoothed solution converges to the nonsmooth Bingham solution at rate
$O(\eps^{1/2})$ in the $H_0^1$ seminorm as $\eps\to0$.

The Bingham problem is solved by a Deep Ritz method, so we relate the energy
error to the error of the switching quantity. Let
$\widehat u$ be a neural approximation satisfying
\begin{equation}
    E_\eps(\widehat u)-E_\eps(u_\eps)
    \le
    \delta_\eps.
    \label{eq:bingham_energy_gap}
\end{equation}
By \eqref{eq:bingham_strong_convexity},
\begin{equation}
    \norm{\nabla(\widehat u-u_\eps)}_{L^2(\Om)}^2
    \le
    \frac{2}{\mu}\delta_\eps.
    \label{eq:bingham_training_error}
\end{equation}
By the triangle inequality, \eqref{eq:bingham_smoothing_error} and
\eqref{eq:bingham_training_error} give
\begin{equation}
    \norm{\nabla(\widehat u-u_0)}_{L^2(\Om)}
    \le
    \sqrt{\frac{2\delta_\eps}{\mu}}
    +
    \sqrt{\frac{\tau_y\abs{\Om}}{\mu}\,\eps}.
    \label{eq:bingham_total_gradient_error}
\end{equation}
Since $\abs{\abs{\nabla\widehat u}-\abs{\nabla u_0}}\le\abs{\nabla(\widehat u-u_0)}$
pointwise, the energy error and the smoothing error together control the
$L^2$ error of the shear rate.

\subsubsection{Thresholded plug recovery}

The regularized Bingham problem generally does not preserve an exact
zero-shear plateau. We therefore recover the plug from a low-shear region.
For $a>0$, define
\begin{equation}
    P_a(v)
    =
    \{x\in\Om:\abs{\nabla v(x)}\le a\},
    \label{eq:bingham_thresholded_plug}
\end{equation}
and let
\begin{equation}
    M_{\mathrm p}(t)
    =
    \abs{\{x\in\Om:0<\abs{\nabla u_0(x)}\le t\}},
    \qquad
    t>0,
    \label{eq:bingham_margin}
\end{equation}
be the plateau margin function. It measures the yielded region just outside
the exact plug where the shear rate is small.

Proposition~\ref{prop:recovery}(b) and the gradient bounds above give an estimate of the error of the recovered plug.

\begin{corollary}
\label{cor:bingham_plug}
Let $\widehat u$ be a neural approximation satisfying
\[
    E_\eps(\widehat u)-E_\eps(u_\eps)
    \le
    \delta_\eps.
\]
Then, for every $a>0$,
\begin{equation}
    \abs{P_a(\widehat u)\triangle P_0}
    \le
    M_{\mathrm p}(2a)
    +
    \frac{1}{a^2}
    \left(
        \sqrt{\frac{2\delta_\eps}{\mu}}
        +
        \sqrt{\frac{\tau_y\abs{\Om}}{\mu}\,\eps}
    \right)^2.
    \label{eq:bingham_plug_neural}
\end{equation}
For the exact smoothed solution $u_\eps$,
\begin{equation}
    \abs{P_a(u_\eps)\triangle P_0}
    \le
    M_{\mathrm p}(2a)
    +
    \frac{\tau_y\abs{\Om}}{\mu}
    \frac{\eps}{a^2}.
    \label{eq:bingham_plug_exact}
\end{equation}
\end{corollary}

\begin{proof}
Since
\[
    \bigl|\abs{\nabla v}-\abs{\nabla u_0}\bigr|
    \le
    \abs{\nabla(v-u_0)},
\]
we have
\[
    \norm{\abs{\nabla v}-\abs{\nabla u_0}}_{L^2(\Om)}
    \le
    \norm{\nabla(v-u_0)}_{L^2(\Om)}.
\]
Applying Proposition~\ref{prop:recovery}(b) with $g_0=\abs{\nabla u_0}$ and
$\widehat g=\abs{\nabla v}$, together with
\eqref{eq:bingham_total_gradient_error} for $v=\widehat u$ and
\eqref{eq:bingham_smoothing_error} for $v=u_\eps$, yields
\eqref{eq:bingham_plug_neural} and \eqref{eq:bingham_plug_exact}.
\end{proof}

Thus the energy error and the smoothing error control the recovery of the
plug through the error of the shear rate. By continuity of the Lebesgue
measure, $M_{\mathrm p}(2a_\eps)\to0$ as $a_\eps\to0$. The exact smoothed
solution therefore satisfies
\[
    \abs{P_{a_\eps}(u_\eps)\triangle P_0}
    \longrightarrow0
\]
whenever
\[
    a_\eps\longrightarrow0,
    \qquad
    \frac{\eps}{a_\eps^2}\longrightarrow0.
\]
For the flow in a duct, this is a condition under which the low-shear region
of a regularized solution converges in measure to the plug. For viscoplastic
flow, the velocity of a regularized model is known to converge as the
regularization parameter tends to zero \cite{glowinski1981,frigaard2005}. The
plug is a different matter. According to the review \cite{balmforth2014}, the
plug regions are read off from a regularized solution through a contour of
the stress or of the strain rate, and no theory guarantees that they converge
to the true ones. Computations have nevertheless reproduced known yield
surfaces in some flows \cite{burgos1999}, and criteria based on the strain
rate are used in practice \cite{liu2002}; see also \cite{saramito2017}.

For a neural approximation the threshold has to be related to the energy
excess as well. Let
\begin{equation}
    B_{\eps,\theta}
    =
    \left(
        \sqrt{\frac{2\delta_\eps}{\mu}}
        +
        \sqrt{\frac{\tau_y\abs{\Om}}{\mu}\,\eps}
    \right)^2
    \label{eq:bingham_B}
\end{equation}
be the bound on the squared $L^2$ error of the shear rate in
\eqref{eq:bingham_plug_neural}. For fixed $\mu$, $\tau_y$, and $\Om$ it is at
most a constant multiple of $\delta_\eps+\eps$. By
\eqref{eq:bingham_plug_neural},
\[
    \abs{P_{a_\eps}(\widehat u)\triangle P_0}
    \longrightarrow0
\]
whenever
\[
    a_\eps\longrightarrow0,
    \qquad
    \frac{B_{\eps,\theta}}{a_\eps^2}\longrightarrow0.
\]

\begin{remark}[Threshold and numerical error]
\label{rem:bingham_threshold}
Suppose that $M_{\mathrm p}(t)\le Ct^\beta$ for $0<t\le t_0$. By
Corollary~\ref{cor:recovery_rate}(b) with $B=B_{\eps,\theta}$, the threshold
$a=B_{\eps,\theta}^{1/(\beta+2)}$ gives
\[
    \abs{P_a(\widehat u)\triangle P_0}
    \le
    (2^\beta C+1)\,B_{\eps,\theta}^{\beta/(\beta+2)}
\]
as soon as $2B_{\eps,\theta}^{1/(\beta+2)}\le t_0$. For the exact smoothed
solution, $B_{\eps,\theta}$ reduces to $(\tau_y\abs{\Om}/\mu)\,\eps$ and the
threshold scales like $\eps^{1/(\beta+2)}$. A threshold that depends on $\eps$
alone is therefore justified for $u_\eps$, and for approximations whose energy
excess decreases at least as fast as $\eps$. Under a fixed training budget,
$\delta_\eps$ may not decrease with $\eps$. Then $B_{\eps,\theta}$ does not
tend to zero, and decreasing $\eps$ alone does not reduce the bound. The
argument uses $\delta_\eps$ and $\eps$ only through a bound on
$\norm{\abs{\nabla\widehat u}-\abs{\nabla u_0}}_{L^2(\Om)}^2$. Any other bound
$B$ on this quantity may be used in the same way.
\end{remark}
\section{Numerical experiments}
\label{sec:results}

This section examines stability, smoothing, and continuation in computations.
Section~\ref{sec:model_analysis} analyzed two model problems, the
near-resonant reaction equation (Section~\ref{sec:near}) and Bingham flow
(Section~\ref{sec:bingham}). For these we ask three questions. Do the
estimates describe the errors of trained networks? What does smoothing
contribute to the recovery of the switching set? What does continuation add
when the training budget is limited? Section~\ref{sec:hjb} then considers a
Hamilton--Jacobi--Bellman (HJB) equation as an extension; it lies outside the
analysis.

\subsection{Experimental setup and evaluation metrics}
\label{sec:setting}

\paragraph{Evaluation metrics.}
We measure the accuracy of the solution by the relative $L^2$ error $e_2(u_\theta; u) = \norm{u_\theta - u}_{L^2}/\norm{u}_{L^2}$ and by the relative $H^1$-seminorm error. Here $u_\theta$ is the network and $u$ is the reference solution.
For switching sets we compute the intersection over union ($\IoU$) of the estimated set $A$ and the reference set $B$,
\begin{equation}
    \IoU(A,B) = \frac{\abs{A\cap B}}{\abs{A\cup B}},
\end{equation}
where $\abs{\cdot}$ is the Lebesgue measure. The two sets agree exactly when $\IoU = 1$. Where the exact switching set is known, we also report the measure of the symmetric difference $\abs{A\triangle B}$ divided by $\abs{\Om}$, which is the quantity bounded in Sections~\ref{sec:recovery} and~\ref{sec:model_analysis}.
Some metrics are specific to a model: the soft-mode component of the error for the reaction equation, the thresholded plug error for Bingham flow, and the policy error for the HJB equation.

\paragraph{Reference solutions.}
The networks are compared either with the exact nonsmooth solution $u_0$ or with a high-resolution numerical reference $u_{\eps_\star}$ of the smoothed PDE. Each experiment states which one is used.

\paragraph{Numerical setup.}
In all experiments the solution is approximated by a fully connected network $u_\theta$ with 3 or 4 hidden layers of width 48 or 64 (for example, layer sizes $[d, 64, 64, 64, 1]$) and $\tanh$ activation.
Dirichlet boundary conditions are imposed exactly by multiplying the network output by a geometric boundary factor $b_\Omega(x)$.
For a fair comparison, continuation and direct training use the same computational budget: the same network architecture, initialization, sampling strategy, and total number of optimizer updates.
Appendix~\ref{app:details} lists the network architecture and the hyperparameters for each problem.

\FloatBarrier

\subsection{Near-resonant reaction: spectral stability and phase recovery}
\label{sec:near}

This example verifies the analysis of the reaction problem near resonance. We confirm the first-order smoothing error and show that, for small spectral gaps, the network error concentrates in the soft mode, that is, the eigenmode of the linearized operator with the smallest eigenvalue, and governs phase recovery.

\begin{figure}[htbp]
\centering
\begin{minipage}[b]{0.56\textwidth}
\centering
\includegraphics[width=\textwidth]{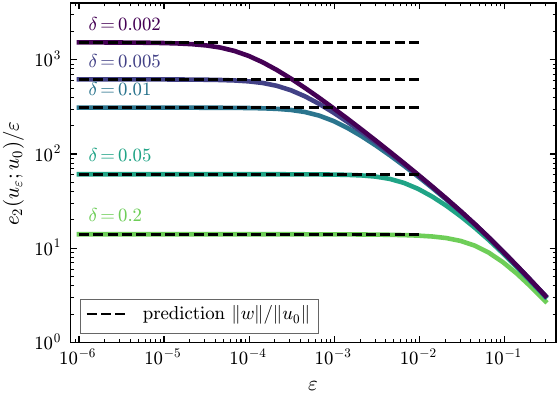}\\
{\small (a)}
\end{minipage}\hfill
\begin{minipage}[b]{0.42\textwidth}
\centering
\includegraphics[width=\textwidth]{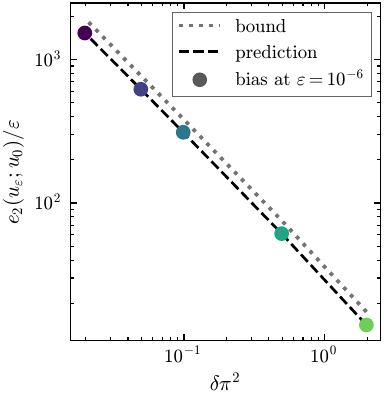}\\
{\small (b)}
\end{minipage}
\caption{Smoothing error for the near-resonant reaction problem. (a) Scaled error $e_2(u_\eps;u_0)/\eps$ versus $\eps$. (b) First-order coefficient versus the spectral gap; dashed curves show Theorem~\ref{thm:expansion} and the bound of Proposition~\ref{prop:near}.}
\label{fig:near_bias}
\end{figure}

\paragraph{Benchmark and smoothing error.}
On the unit square $\Omega=(0,1)^2$, we consider
\begin{equation}
    -\Delta u+\kappa_\delta |u|=f_\delta
    \quad\text{in }\Omega,
    \qquad
    u=0
    \quad\text{on }\partial\Omega,
    \label{eq:reaction_pde}
\end{equation}
with $\kappa_\delta=(2-\delta)\pi^2$, so that $\lambda_1-\kappa_\delta=\delta\pi^2$. We prescribe the manufactured solution
\begin{equation}
    u_0=-\phi_{11}+0.26\,\phi_{22},
    \qquad
    f_\delta
    =
    -2\pi^2\phi_{11}
    +
    2.08\,\pi^2\phi_{22}
    +
    \kappa_\delta |u_0|,
    \label{eq:manufactured}
\end{equation}
where $\phi_{mn}=\sin(m\pi x)\sin(n\pi y)$. Varying $\delta$ changes the spectral gap, while $u_0$ and its positive phase stay fixed. The positive phase consists of two small regions near opposite corners and occupies $1.24\%$ of the domain. For the linearized operator $T_0=-\Delta+\kappa_\delta\sign(u_0)$, Proposition~\ref{prop:rayleigh} with $\phi_1=\phi_{11}$ gives
\begin{equation}
    \delta\pi^2
    \le
    \lambda_{\min}(T_0)
    \le
    \delta\pi^2+8\kappa_\delta I_P,
    \qquad
    I_P
    =
    \int_{\{u_0>0\}}\phi_{11}^2\,\dd x
    =
    3.06\times10^{-6}.
    \label{eq:reaction_gap}
\end{equation}
At $\delta=0.002$ this is $\lambda_{\min}(T_0)\in[0.01974,0.02022]$. Theorem~\ref{thm:expansion} predicts
\begin{equation}
    \frac{e_2(u_\eps;u_0)}{\eps}
    \longrightarrow
    \frac{\norm{w}_{L^2}}{\norm{u_0}_{L^2}},
    \qquad
    w=T_0^{-1}(\kappa_\delta\mathbf 1).
    \label{eq:reaction_bias_prediction}
\end{equation}
Figure~\ref{fig:near_bias} confirms this limit, and the first-order coefficient grows as the spectral gap decreases. The same computation shows the trade-off in $\eps$. At $\delta=0.002$, raising $\eps$ from $10^{-6}$ to $0.2$ raises the smallest eigenvalue of the linearized operator from $0.02$ to $16.5$, and the relative smoothing error from $1.5\times10^{-3}$ to $0.93$. A large $\eps$ gives a well-conditioned but inaccurate problem, and a small $\eps$ gives the opposite.

\begin{figure}[!htbp]
\centering
\includegraphics[width=0.95\textwidth]{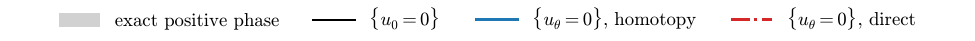}\\[2pt]
\begin{minipage}[b]{0.3727\textwidth}
\centering
\includegraphics[width=\textwidth]{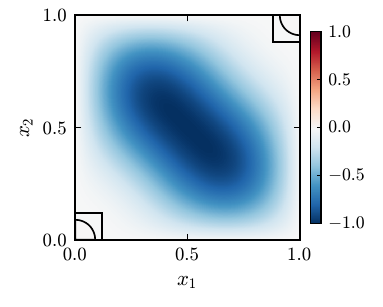}\\
{\small (a)}
\end{minipage}\hfill
\begin{minipage}[b]{0.304\textwidth}
\centering
\includegraphics[width=\textwidth]{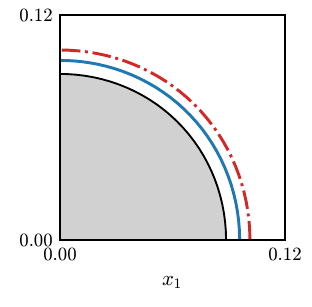}\\
{\small (b)}
\end{minipage}\hfill
\begin{minipage}[b]{0.304\textwidth}
\centering
\includegraphics[width=\textwidth]{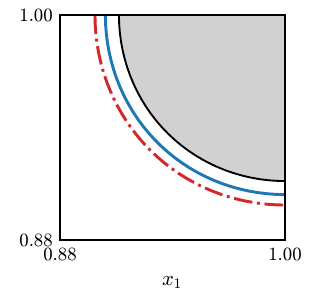}\\
{\small (c)}
\end{minipage}
\caption{Near-resonant reaction problem. (a) Solution $u_0$ and its zero level set. (b,c) Positive phase near the corners $(0,0)$ and $(1,1)$ at $\delta=0.002$ (seed $1234$).}
\label{fig:near_phase}
\end{figure}

\paragraph{Neural error and phase recovery.}
We fix $\eps_\star=10^{-6}$ and train a four-layer $\tanh$ network of width $64$ on the normalized strong residual, either directly at $\eps_\star$ or by continuation from $\eps_0=0.2$. Errors are measured against an independent reference solution $u_{\eps_\star}$. For all $23$ networks trained with $\delta\le0.01$, at least $99.94\%$ of the squared $L^2$ error lies in the fundamental mode $\phi_{11}$. At $\delta=0.002$ the residual acts on this mode with an effective eigenvalue of about $0.02$, whereas perturbations orthogonal to $\phi_{11}$ satisfy
\begin{equation}
    \frac{\langle T_0e,e\rangle}{\norm{e}_{L^2}^2}
    \ge
    5\pi^2-\kappa_\delta
    =
    (3+\delta)\pi^2.
    \label{eq:reaction_orthogonal_gap}
\end{equation}
The residual is therefore about three orders of magnitude less sensitive to the dominant error than to the other modes (Appendix~\ref{app:near_details}). This soft-mode error decides the switching set. At $\delta=0.05$ all networks attain $\IoU\ge0.993$, whereas at $\delta=0.002$ the $\IoU$ ranges from $0.37$ to $0.94$ (Figure~\ref{fig:near_phase}).

\begin{figure}[!htbp]
\centering
\begin{minipage}[b]{0.496\textwidth}
\centering
\includegraphics[width=\textwidth]{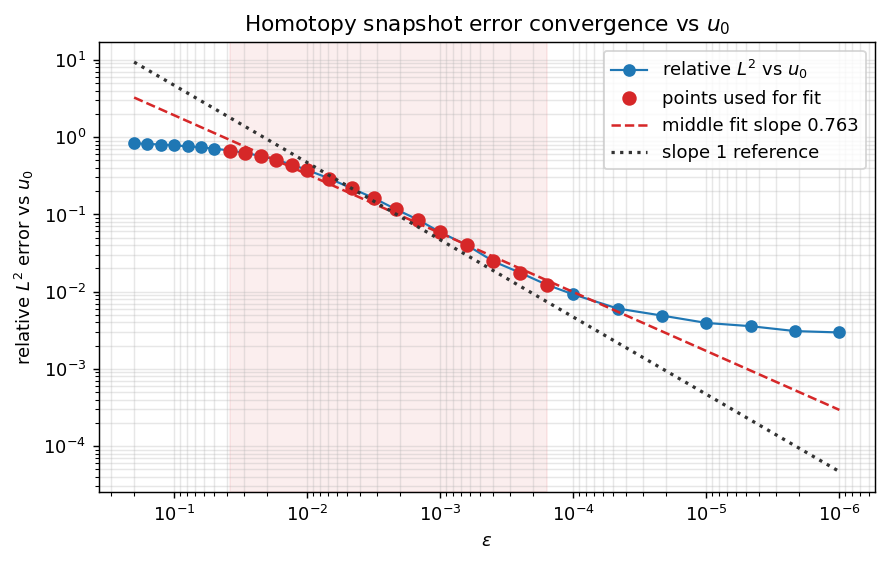}\\
{\small (a)}
\end{minipage}\hfill
\begin{minipage}[b]{0.484\textwidth}
\centering
\includegraphics[width=\textwidth]{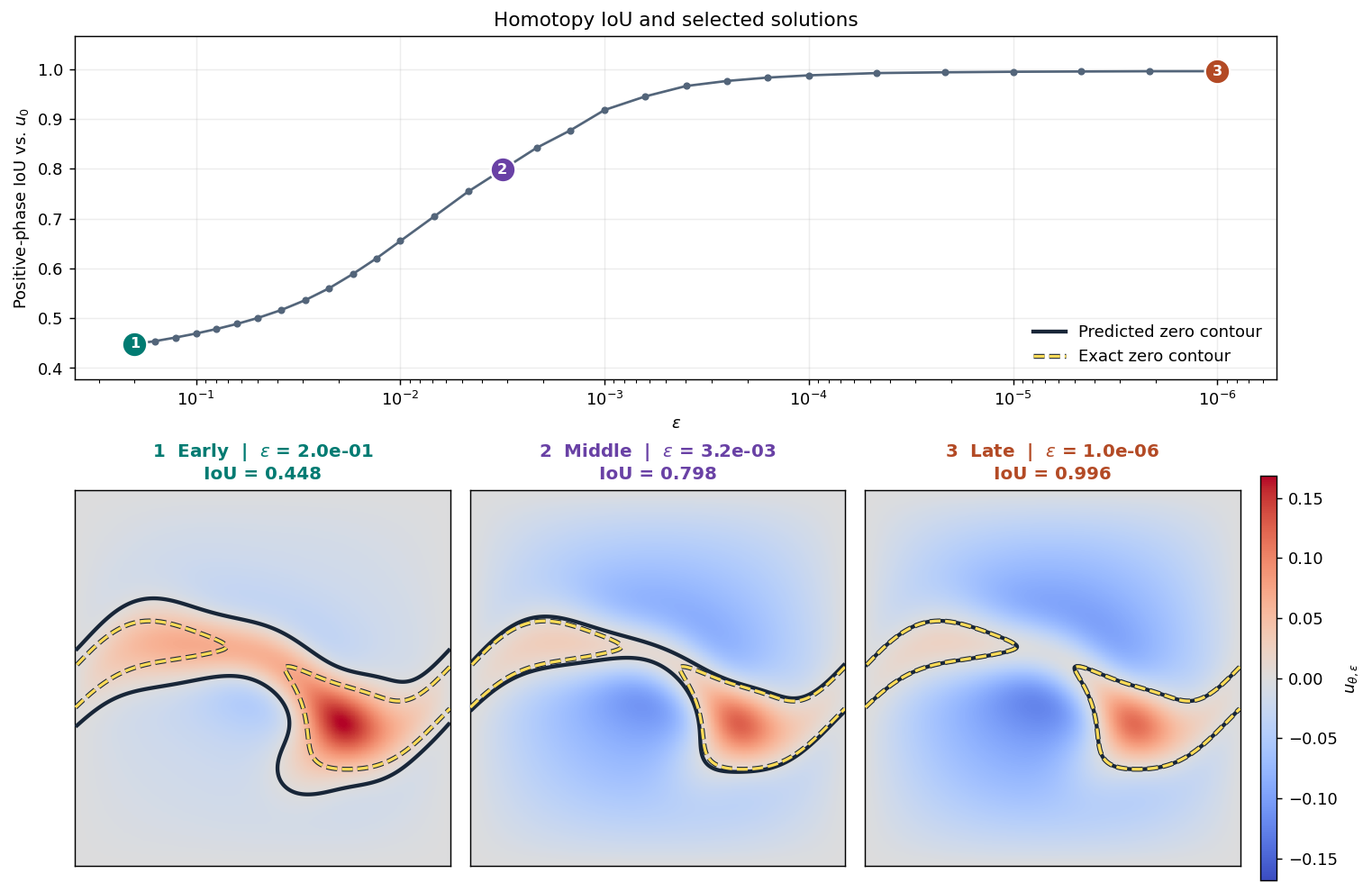}\\
{\small (b)}
\end{minipage}
\caption{Second manufactured solution at $\delta=0.002$ (seed $1$): the network along the continuation path. (a) Relative $L^2$ error against $u_0$. (b) Positive-phase $\IoU$ and three snapshots.}
\label{fig:path}
\end{figure}

\paragraph{A second manufactured solution.}
\label{sec:path}
We repeat the experiment at $\delta=0.002$ with a solution whose positive phase is larger and more complex,
\[
    u_0(x,y)=3\,x(1-x)\,y(1-y)\,g(x,y),
    \qquad
    f_\delta=-\Delta u_0+\kappa_\delta\abs{u_0},
\]
where the smooth function $g$ is given in Appendix~\ref{app:near_details}. The positive phase occupies $10.8\%$ of the domain. Along the continuation path from $\eps_0=0.2$ to $\eps_\star=10^{-6}$ the network approaches $u_0$ (Figure~\ref{fig:path}). Over five seeds, the final networks attain a relative $L^2$ error of $0.29\%\pm0.10\%$ and a positive-phase $\IoU$ of $0.9963\pm0.0016$.

\FloatBarrier
\subsection{Bingham flow: neural error and plug recovery}
\label{sec:bingham}

This example examines the recovery of the plug in a Bingham flow solved by
the Deep Ritz method. Unlike in the reaction problem, the switching quantity
is the shear rate $|\nabla u|$ and not the solution itself, and the plug is
read off from the network through a threshold. The network is trained by
minimizing the regularized Bingham energy
\begin{equation}
    E_\eps(u_\theta)
    =
    \int_\Omega
    \left[
        \frac{\mu}{2}|\nabla u_\theta|^2
        +
        \tau_y\rho_\eps(\nabla u_\theta)
        -
        f u_\theta
    \right]\dd x
    \label{eq:bingham_exp_energy}
\end{equation}
at a target smoothing parameter $\eps_\star$. The homogeneous Dirichlet
boundary condition is imposed exactly through a boundary factor. We first
consider a disk, where the nonsmooth problem has an explicit solution. There
we compare the low-shear region of the network with the exact plug $P_0$,
which separates the smoothing error, the neural approximation error, and the
effect of the threshold. We then consider three cross-sections without
explicit solutions. Finally we compare continuation with direct training on
one of them. All networks on the disk are trained by continuation. That
experiment concerns the propagation of errors and the threshold, and it makes
no comparison with direct training.

\paragraph{Numerical check of the error bounds on a disk.}
Let $\Omega=B_1(0)$, $\mu=1$, $f=10$, and $\tau_y=1.5$. The minimizer of $E_0$ is radial,
\[
    u_0(r)=1.225-2.5\,(r-0.3)_+^2,
    \qquad
    \abs{\nabla u_0}=5\,(r-0.3)_+,
\]
so the exact plug is $P_0=\{r\le0.3\}$ with $\abs{P_0}/\abs{\Om}=0.09$, and the margin function \eqref{eq:bingham_margin} satisfies $M_{\mathrm p}(t)/\abs{\Om}=0.12\,t+0.04\,t^2$ for $0<t\le3.5$ ($\beta=1$ in Remark~\ref{rem:bingham_threshold}). The smoothed radial minimizer $u_\eps$ is computed to machine precision (Appendix~\ref{app:bingham_2d}). Using a generic two-dimensional trial function $u_\theta(x,y)=(1-x^2-y^2)N_\theta(x,y)$, we train networks by continuation from $\eps_0=0.1$ to $\eps_\star\in\{10^{-2},10^{-3},2\times10^{-4},10^{-5}\}$ across three seeds each, and measure $D(a)=\abs{P_a(u_\theta)\triangle P_0}/\abs{\Om}$ with $P_a(u_\theta)=\{x\in\Om:\abs{\nabla u_\theta(x)}\le a\}$. We write $e_g=\norm{\abs{\nabla u_\theta}-\abs{\nabla u_0}}_{L^2(\Om)}$ for the shear-rate error.

\begin{table}[htbp]
\centering\small
\setlength{\tabcolsep}{5pt}
\caption{Bingham flow in the unit disk (mean $\pm$ standard deviation over three seeds). Plug errors are percentages of the exact plug area. The last row uses the exact solution through the shear-rate error $e_g$.}
\label{tab:disk}
\begin{tabular}{lcccc}
\toprule
$\eps_\star$ & $10^{-2}$ & $10^{-3}$ & $2\times10^{-4}$ & $10^{-5}$\\
\midrule
relative $L^2$ error of $u_\theta$ (\%) & $0.142\pm0.026$ & $0.133\pm0.029$ & $0.131\pm0.031$ & $0.109\pm0.045$\\
neural gradient error & $0.0243\pm0.0030$ & $0.0295\pm0.0017$ & $0.0307\pm0.0003$ & $0.0272\pm0.0037$\\
smoothing gradient error & $9.15\times10^{-3}$ & $1.12\times10^{-3}$ & $2.49\times10^{-4}$ & $1.45\times10^{-5}$\\
\midrule
plug error, $a=0.05$ (\%) & $15.3\pm2.6$ & $12.2\pm1.9$ & $13.5\pm1.0$ & $10.1\pm3.7$\\
plug error, $a=\eps_\star^{1/3}$ (\%) & $30.5\pm1.8$ & $5.0\pm1.7$ & $10.0\pm1.0$ & $24.5\pm4.0$\\
plug error, $a=e_g^{2/3}$ (\%, oracle) & $1.6\pm0.6$ & $3.4\pm1.1$ & $3.2\pm1.2$ & $3.4\pm1.0$\\
\bottomrule
\end{tabular}
\end{table}

\begin{figure}[htbp]
\centering
\includegraphics[width=\textwidth]{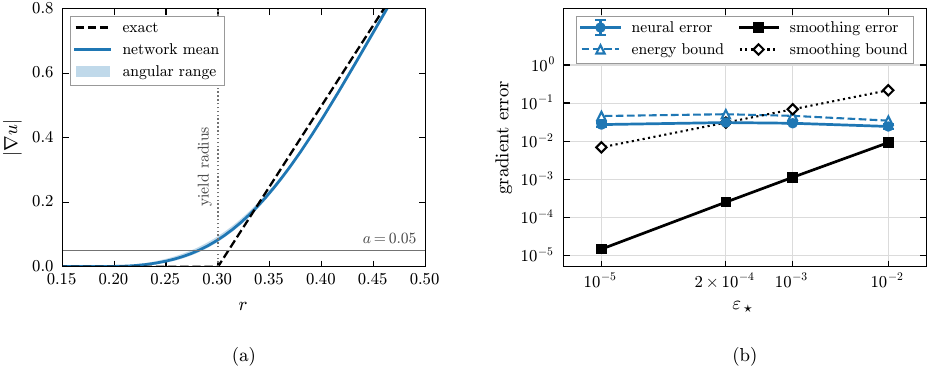}
\caption{Bingham flow in the unit disk. (a) Shear rate near the yield radius for one network ($\eps_\star=2\times10^{-4}$). (b) Gradient errors and their bounds versus $\eps_\star$.}
\label{fig:disk}
\end{figure}

Table~\ref{tab:disk} and Figure~\ref{fig:disk} confirm the error structure of Section~\ref{sec:bingham_theory}. Across all targets, the velocity error is around $0.1\%$, whereas the plug error $D(0.05)/0.09$ is $10\%$ to $15\%$ because the network smooths the kink at $r=0.3$ into a transition layer where $\abs{\nabla u_\theta}\approx 0.07\text{--}0.10$ (Figure~\ref{fig:disk}(a)). As $\eps_\star$ decreases, the smoothing error $\norm{\nabla(u_{\eps_\star}-u_0)}_{L^2(\Om)}$ decays nearly linearly, while the neural gradient error $\norm{\nabla(u_\theta-u_{\eps_\star})}_{L^2(\Om)}$ stays flat under the fixed budget and is the larger of the two at every target, by more than an order of magnitude for $\eps_\star\le10^{-3}$ (Figure~\ref{fig:disk}(b)). Consequently, the smoothing-only threshold $a=\eps_\star^{1/3}$ does not improve monotonically with $\eps_\star$, whereas the optimal threshold aligns with the total-error scale $e_g^{2/3}$ of Corollary~\ref{cor:recovery_rate}(b) (Table~\ref{tab:disk}). Finally, the energy-to-gradient bound \eqref{eq:bingham_training_error} closely tracks the measured neural gradient error, while the set bound in Corollary~\ref{cor:bingham_plug} is conservative because Chebyshev's inequality ignores that the gradient error is concentrated near the yield surface.

\paragraph{Neural approximation on complex cross-sections.}
We next consider three cross-sections without explicit solutions: the square $(-1,1)^2$, the L-shaped duct $(-1,1)^2\setminus[0,1]^2$, and the eccentric annulus $B_1(0)\setminus\overline{B_{0.3}(0.5,0)}$, with $\mu=1$, $f=10$, $\tau_y=1.5$ ($1.6$ for the annulus), and $\eps_\star=2\times10^{-4}$. The networks are trained by continuation and compared with $P_1$ finite-element solutions of the smoothed problem. The comparison therefore measures the neural approximation error at fixed $\eps_\star$, not the distance to the plug of the nonsmooth problem.

\begin{figure}[htb]
\centering
\includegraphics[width=\textwidth]{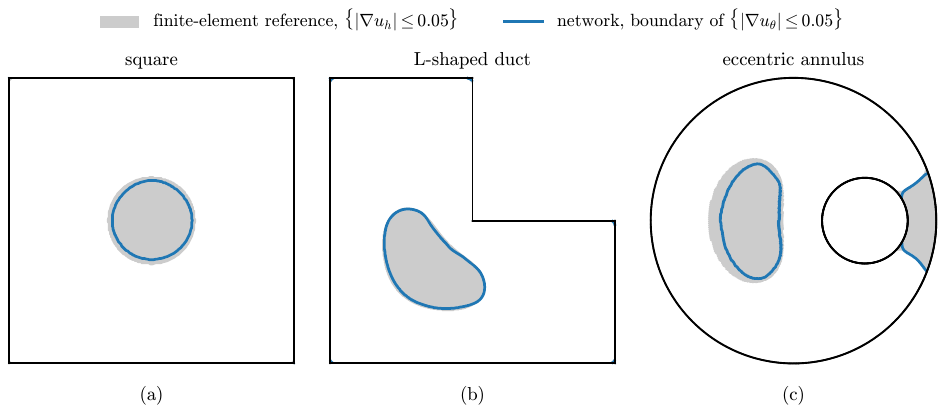}
\caption{Low-shear regions $\{\abs{\nabla u}\le0.05\}$ at $\eps_\star=2\times10^{-4}$ on (a) the square, (b) the L-shaped duct, and (c) the eccentric annulus.}
\label{fig:bingham_2d}
\end{figure}

Table~\ref{tab:geometries} and Figure~\ref{fig:bingham_2d} show the same ordering as on the disk. The velocity is accurate to $0.1\%$--$1\%$, the gradient is four to sixteen times less accurate, and the low-shear set $\{\abs{\nabla u_\theta}\le0.05\}$ differs from that of the reference in a layer along its edge, with an IoU between $0.75$ and $0.90$. This agrees with Section~\ref{sec:bingham_theory}: the energy controls the gradient, and the gradient, not the velocity, decides the plug. Each row is a single run (Appendix~\ref{app:bingham_2d}).

\begin{table}[htb]
\centering\small
\caption{Bingham flow at $\eps_\star=2\times10^{-4}$ on three cross-sections: errors against $P_1$ finite-element references.}
\label{tab:geometries}
\begin{tabular}{lccc}
\toprule
cross-section & $L^2$ error (\%) & $H^1$ error (\%) & low-shear IoU\\
\midrule
square            & $0.108$ & $1.26$ & $0.793$\\
L-shaped duct     & $0.194$ & $3.16$ & $0.903$\\
eccentric annulus & $1.12$ & $4.72$ & $0.753$\\
\bottomrule
\end{tabular}
\end{table}

\paragraph{Effect of continuation under a fixed training budget.}
On the L-shaped duct we compare continuation with direct training at $\eps_\star$ under the same budget of $7{,}200$ Adam updates, with three seeds each. Continuation uses six smoothing levels of $1{,}200$ updates and restarts the learning rate at every level. Direct training is run with the same six blocks, and with a single learning-rate schedule.

\begin{figure}[htbp]
\centering
\includegraphics[width=0.8\textwidth]{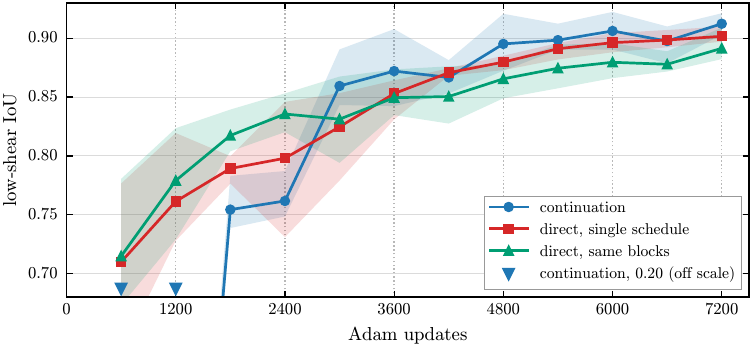}
\caption{Low-shear IoU on the L-shaped duct versus Adam updates (mean and range over three seeds). The learning rate restarts at the dotted lines.}
\label{fig:lshape_budget}
\end{figure}

Figure~\ref{fig:lshape_budget} shows the low-shear IoU during training. During the first two levels continuation solves strongly smoothed problems and is behind. At the third level it overtakes direct training: its mean IoU reaches $0.86$ after $3{,}000$ updates, whereas direct training needs $4{,}200$ updates with the single schedule and $4{,}800$ with the same blocks. By the end of training the differences are small. The mean IoU is $0.91$ for continuation against $0.90$ and $0.89$, and the velocity error is $0.18\%$ for all three methods. Continuation thus speeds up the formation of the low-shear region at intermediate budgets, but the methods are close at the end.

\FloatBarrier
\subsection{Numerical extension: bang--bang HJB control}
\label{sec:hjb}

For a bang--bang HJB equation the switching quantity is a derivative of the value function, and no stability estimate for it is available. We use this example as a numerical extension of the smoothing and continuation strategy, first in one dimension and then in six.

\paragraph{Control problem.}
Let $Z_t\in\R_+^d$ satisfy
\[
    \dd Z_t
    =
    -\alpha_t\,\dd t
    +
    \Sigma\,\dd W_t
    +
    R\,\dd Y_t,
\]
where $Y_t$ keeps the state in the orthant and $\alpha_t\in[0,b]^d$ is the control. Minimizing the discounted cost
\[
    \mathbb E
    \int_0^\infty
    e^{-rt}
    \left(
        h^\top Z_t+\sum_{i=1}^d\alpha_{i,t}
    \right)\dd t
\]
leads to the HJB equation
\begin{equation}
    \frac12 A:D^2V
    +
    h^\top z
    -
    rV
    -
    b\sum_{i=1}^d(\partial_iV-1)^+
    =
    0,
    \qquad
    (R^\top\nabla V)_i=0
    \quad\text{on }\{z_i=0\},
    \label{eq:hjb}
\end{equation}
where $A=\Sigma\Sigma^\top$ \cite{ata2023}. The optimal control is $\alpha_i=b\,\mathbf 1_{\{\partial_iV\ge1\}}$, so the switching quantities are $g_i(V)=\partial_iV-1$. We smooth the positive part by
\[
    \phi_\eps(q)
    =
    \frac12
    \left(
        q+\sqrt{q^2+\eps^2}
    \right),
\]
whose derivative is
\begin{equation}
    \phi_\eps'(q)
    =
    \frac12
    \left(
        1+\frac{q}{\sqrt{q^2+\eps^2}}
    \right).
    \label{eq:hjb_sensitivity}
\end{equation}
For $q<0$ and small $\eps$, $\phi_\eps'(q)$ is close to zero. As long as the approximation keeps a control inactive, the control term hardly responds to changes of $\partial_iV$.

\paragraph{One-dimensional benchmark.}
We first consider
\begin{equation}
    \frac12 V''
    +
    2z
    -
    0.1V
    -
    10(V'-1)^+
    =
    0,
    \qquad
    V'(0)=0.
    \label{eq:hjb1}
\end{equation}
The exact control switches on at $z_*=0.674$. The problem is truncated to $[0,2]$ with the exact value at $z=2$, and both boundary conditions are built into the trial function. Continuation decreases $\eps$ from $\eps_0=0.5$ to $\eps_\star=10^{-3}$. Direct training stays at $\eps_\star$, or uses the nonsmoothed equation. All methods receive $13{,}000$ Adam updates, and each is run $15$ times (three initial states, five seeds; Appendix~\ref{app:hjb_details}).

\begin{figure}[t]
\centering
\includegraphics[width=0.5\textwidth]{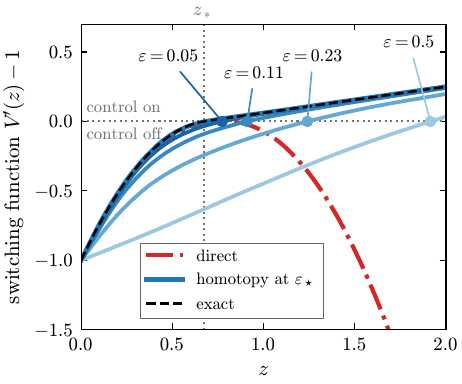}
\caption{One-dimensional HJB equation: switching function $V'(z)-1$. Circles mark where the control switches on.}
\label{fig:hjb_traj}
\end{figure}

\begin{table}[htbp]
\centering\small
\caption{One-dimensional HJB equation (mean $\pm$ standard deviation over $15$ runs). The policy error is the fraction of $[0,2]$ on which the recovered policy is incorrect.}
\label{tab:hjb1_factorial}
\begin{tabular}{lcc}
\toprule
method & $L^2$ error & policy error\\
\midrule
continuation        & $1.08\times10^{-4}\pm5.0\times10^{-5}$ & $0.004\pm0.002$\\
direct              & $7.57\times10^{-2}\pm7.0\times10^{-4}$ & $0.617\pm0.023$\\
direct, nonsmoothed & $7.58\times10^{-2}\pm9.8\times10^{-4}$ & $0.615\pm0.027$\\
\bottomrule
\end{tabular}
\end{table}

Continuation recovers the switch in all $15$ runs, and direct training fails in all $15$, with or without smoothing (Table~\ref{tab:hjb1_factorial}). Figure~\ref{fig:hjb_traj} explains why. The initial networks have $V'-1<0$, so the control is inactive. In this state the sensitivity $\phi_\eps'(V'-1)$ scales like $\eps^2$ and is of order $10^{-7}$ at $\eps_\star$. The control term gives training almost no signal, and the switching function touches zero and turns down again. At $\eps_0=0.5$ the sensitivity is five orders of magnitude larger. The active region forms near the right boundary, and the switch moves inward to $z_*$ as $\eps$ decreases.

\paragraph{Six-dimensional extension.}
We also consider \eqref{eq:hjb} with $d=6$, $A=R=I$, $b=10$, $r=0.1$, and $h=(2,1.9,\dots,1.9)^\top$. The solution is a sum of one-dimensional solutions,
\[
    V(z)=\sum_{i=1}^{6}V_i(z_i),
\]
and the $i$th control switches on at $z_i^*$, with $z_1^*=0.674$ and $z_i^*=0.694$ for $i\ge2$. The network is not given this structure. The equation is imposed on $[0,2]^6$ without data on the outer faces $z_i=2$, because such data are in general not available. It then does not determine the solution: besides $V$, it has solutions in which no control is active. With the exact solution prescribed on the outer faces, both methods recover the six switching sets (Appendix~\ref{app:hjb_details}). Training follows the one-dimensional benchmark, with five seeds.

\begin{table}[htbp]
\centering\small
\caption{Six-dimensional HJB equation (mean $\pm$ standard deviation over five runs).}
\label{tab:hjb6}
\begin{tabular}{lccc}
\toprule
method & policy error & gradient error & residual\\
\midrule
continuation & $0.031\pm0.005$   & $0.027\pm0.004$ & $0.16\pm0.03$\\
direct       & $0.6551\pm0.0001$ & $1.49\pm0.08$   & $0.051\pm0.004$\\
\bottomrule
\end{tabular}
\end{table}

\begin{figure}[htbp]
\centering
\begin{minipage}[b]{0.485\textwidth}
\centering
\includegraphics[width=\textwidth]{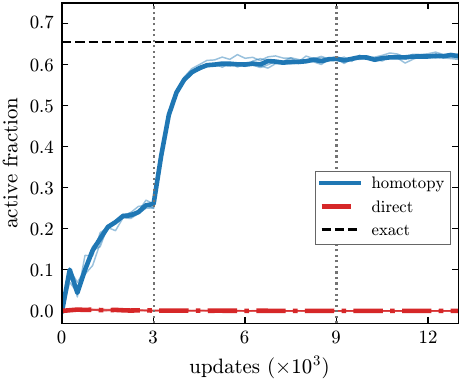}\\
{\small (a)}
\end{minipage}\hfill
\begin{minipage}[b]{0.485\textwidth}
\centering
\includegraphics[width=\textwidth]{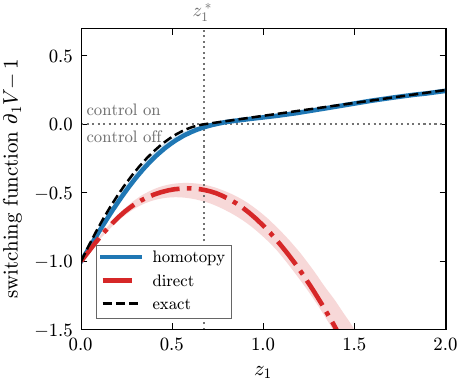}\\
{\small (b)}
\end{minipage}
\caption{Six-dimensional HJB equation. (a) Fraction of states with an active control during training. (b) Switching function $\partial_1V-1$ of the first control versus $z_1$.}
\label{fig:hjb6}
\end{figure}

Direct training never activates a control (Figure~\ref{fig:hjb6}), and yet it attains the smaller residual (Table~\ref{tab:hjb6}): the network approaches a control-free solution of the equation on the box. Continuation activates the controls at $\eps_0$ and recovers all six switching sets, with a policy error of about $3\%$. A smaller residual therefore does not give a better policy when no stability estimate connects the residual to the derivatives that determine the control. Similar observations have been made for Hamilton--Jacobi equations. Almost-everywhere solutions other than the viscosity solution have zero residual \cite{jimenez2026}, and on a truncated domain without boundary data the equation does not determine the solution \cite{kim2025}.

The HJB experiments show the smoothing trade-off in its sharpest form. A small $\eps$ gives an accurate equation but no sensitivity when the current policy is wrong, and a large $\eps$ makes the switching structure easy to learn. Continuation connects the two.

\section{Conclusion}
\label{sec:conclusion}

We studied when a neural approximation recovers a switching set that is
determined by the solution. A small residual or an accurate field is not
enough. What matters is the error of the switching quantity, and a margin
condition turns this error into a bound for the set. For the reaction
equation and for Bingham flow, stability estimates give such bounds, and the
experiments follow them. Near resonance the error of the networks lies in the
softest mode of the linearized operator. In Bingham flow the velocity is
accurate while the plug is not, and the threshold has to match the total
error of the shear rate, not the smoothing parameter alone.

Smoothing makes the problem easier to train at the price of a controlled
error, and continuation connects the easy problem to the accurate one. Its
benefit depends on the problem. It is visible at intermediate
budgets in Bingham flow, and it is decisive for the bang--bang
HJB equation, where direct training does not find the switch. Open questions
are a stability estimate for switching quantities that are derivatives, the
verification of margin conditions for computed solutions, and the choice of
the threshold from computable quantities.

\section*{Declarations}
\paragraph{Funding.} No funding was received for conducting this study.

\paragraph{Competing interests.} The authors have no competing interests to
declare that are relevant to the content of this article.

\paragraph{Data availability.} No external datasets were used. All data in
this article are generated by the codes described below.

\paragraph{Code availability.}
The code for reproducing the numerical experiments will be made publicly available upon publication.

\paragraph{Use of AI tools.}
The authors conceived the research ideas, formulated the problems, and developed the proof strategies independently. During the preparation of this work, the authors used Claude (Anthropic) to assist with code development for the numerical experiments, GPT-5.6 Pro (OpenAI) to verify mathematical proofs, and Gemini (Google) for language polishing. The authors thoroughly reviewed, verified, and edited all generated content and take full responsibility for the integrity and accuracy of the article.

\FloatBarrier
\bibliographystyle{unsrtnat}
\bibliography{references}

\FloatBarrier
\appendix
\section{Proofs}
\label{app:proofs}

\subsection{Near-resonant reaction}
\label{app:near_proofs}

\paragraph{Proof of Proposition~\ref{prop:near}.}
Let $V=H_0^1(\Om)$ and $F_\eps(v)=-\Delta v+\kappa\rho_\eps(v)-f\in V^*$ for
$\eps\ge0$. Each $\rho_\eps$ is $1$-Lipschitz, so for $e=v-w$
\begin{equation}
 \langle F_\eps(v)-F_\eps(w),e\rangle
 \ge\norm{\nabla e}^2-\kappa\norm e^2
 \ge\Bigl(1-\frac\kappa{\lambda_1}\Bigr)\norm{\nabla e}^2
 \ge(\lambda_1-\kappa)\norm e^2,
 \label{eq:near_monotone}
\end{equation}
with $L^2$ norms. Hence $F_\eps$ is strongly monotone, and it is hemicontinuous
and coercive; the Browder--Minty theorem gives a unique solution $u_\eps$.

For $v\in V$ with $r_\eps(v)=F_\eps(v)\in L^2$, test the identity
$F_0(v)-F_0(u_0)=r_\eps(v)+\kappa(\abs v-\rho_\eps(v))$ with $e=v-u_0$. By
\eqref{eq:near_monotone} and Lemma~\ref{lem:smoothing}(a),
\[
 (\lambda_1-\kappa)\norm e^2\le\langle F_0(v)-F_0(u_0),e\rangle
 \le\bigl(\norm{r_\eps(v)}+\kappa\eps\abs\Om^{1/2}\bigr)\norm e,
\]
which is \eqref{eq:reaction_total_error}. Taking $v=u_\eps$, so
that $r_\eps(v)=0$, gives \eqref{eq:reaction_smoothing_error}. Using the middle term of
\eqref{eq:near_monotone} and $\norm e\le\lambda_1^{-1/2}\norm{\nabla e}$
instead yields
\begin{equation}
 \norm{\nabla(u_\eps-u_0)}\le\frac{\kappa\lambda_1^{1/2}\abs\Om^{1/2}}{\lambda_1-\kappa}\,\eps.
 \label{eq:near_h1}
\end{equation}

\paragraph{Proof of Theorem~\ref{thm:expansion}.}
Let $w_\eps=(u_\eps-u_0)/\eps$, $s=\sign(u_0)$, and
\[
 a_\eps=\frac{\rho_\eps(u_\eps)-\rho_\eps(u_0)}{u_\eps-u_0}\ \text{ where }u_\eps\ne u_0,
 \quad a_\eps=\rho_\eps'(u_0)\ \text{ otherwise},\qquad
 h_\eps=\frac{\abs{u_0}-\rho_\eps(u_0)}{\eps}.
\]
Then $\abs{a_\eps}\le1$, $0\le h_\eps\le1$ by Lemma~\ref{lem:smoothing}, and
subtracting the weak forms of the equations for $u_\eps$ and $u_0$ gives
\begin{equation}
 \int_\Om\nabla w_\eps\cdot\nabla\varphi\dd x+\kappa\int_\Om a_\eps w_\eps\varphi\dd x
 =\kappa\int_\Om h_\eps\varphi\dd x\qquad\forall\varphi\in H_0^1(\Om).
 \label{eq:w_eps}
\end{equation}
\emph{Bounds and pointwise limits.} By \eqref{eq:near_h1}, $(w_\eps)$ is bounded
in $H_0^1(\Om)$. Since
$\abs{u_0}-\rho_\eps(u_0)=\eps-\eps^2/(\sqrt{u_0^2+\eps^2}+\abs{u_0})$, we have
$\abs{1-h_\eps}\le\eps/(2\abs{u_0})$ on $\{u_0\ne0\}$, so $h_\eps\to1$ almost
everywhere and, by dominated convergence, in $L^2(\Om)$. Let $\eps_n\to0$. By
Proposition~\ref{prop:near}, $u_{\eps_n}\to u_0$ in $L^2$, so along a subsequence
(not relabeled) $u_{\eps_n}\to u_0$ almost everywhere. At such a point $x$ with
$u_0(x)\ne0$, for large $n$ the value $u_{\eps_n}(x)$ has the sign of $u_0(x)$
and modulus at least $\abs{u_0(x)}/2$; by the mean value theorem
$a_{\eps_n}(x)=\xi_n/\sqrt{\xi_n^2+\eps_n^2}$ for some $\xi_n$ between
$u_{\eps_n}(x)$ and $u_0(x)$, hence $a_{\eps_n}(x)\to s(x)$. Since $\{u_0=0\}$ is
null, $a_{\eps_n}\to s$ almost everywhere.

\emph{Weak limit.} Passing to a further subsequence,
$w_n=w_{\eps_n}\rightharpoonup\widetilde w$ in $H_0^1(\Om)$ and $w_n\to\widetilde w$
in $L^2(\Om)$. For $\varphi\in H_0^1(\Om)$,
\[
 \int a_nw_n\varphi-\int s\widetilde w\varphi
 =\int a_n(w_n-\widetilde w)\varphi+\int(a_n-s)\widetilde w\varphi\to0,
\]
the first term because $\abs{a_n}\le1$ and $w_n\to\widetilde w$ in $L^2$, the
second by dominated convergence with majorant $2\abs{\widetilde w\varphi}$.
Hence $\widetilde w$ solves \eqref{eq:first_order}. The bilinear form
$\int\nabla v\cdot\nabla\varphi+\kappa\int sv\varphi$ is coercive on
$H_0^1(\Om)$, because $s\ge-1$ gives the lower bound
$(1-\kappa/\lambda_1)\norm{\nabla v}^2$ on the diagonal, so by the Lax--Milgram
lemma $\widetilde w=w$ is unique.

\emph{Strong convergence.} Subtracting \eqref{eq:first_order} from
\eqref{eq:w_eps} and testing with $e_n=w_n-w$,
\begin{align*}
 \Bigl(1-\frac\kappa{\lambda_1}\Bigr)\norm{\nabla e_n}^2
 &\le\norm{\nabla e_n}^2+\kappa\int a_ne_n^2
 =\kappa\int(h_n-1)e_n-\kappa\int(a_n-s)we_n\\
 &\le\kappa\bigl(\norm{h_n-1}+\norm{(a_n-s)w}\bigr)\norm{e_n}.
\end{align*}
The right-hand side tends to zero, because $(e_n)$ is bounded in $L^2$,
$h_n\to1$ in $L^2$, and $(a_n-s)w\to0$ in $L^2$ by dominated convergence. Thus
$w_n\to w$ in $H_0^1(\Om)$. Since every sequence $\eps_n\to0$ has a subsequence
with this property and the limit is unique, $w_\eps\to w$ as $\eps\to0^+$.
Finally, $\bigl|\norm{u_\eps-u_0}-\eps\norm w\bigr|\le\eps\norm{w_\eps-w}=o(\eps)$,
and since $T_0$ is self-adjoint, positive, and has compact resolvent,
$\norm w=\norm{T_0^{-1}(\kappa\mathbf 1)}\le\kappa\abs\Om^{1/2}/\lambda_{\min}(T_0)$;
the lower bound in \eqref{eq:rayleigh} uses only $s\ge-1$.

For the unshifted smoothing of Remark~\ref{rem:shift}, Proposition~\ref{prop:near}
holds verbatim because $\sqrt{s^2+\eps^2}$ is $1$-Lipschitz and within $\eps$
of $\abs s$. In the proof, $h_\eps$ is replaced by
$(\abs{u_0}-\sqrt{u_0^2+\eps^2})/\eps\in[-1,0]$, which tends to zero almost
everywhere, and the limit equation becomes $T_0\widetilde w=0$, so
$\widetilde w=0$.

\subsection{Bingham flow}
\label{app:bingham_proofs}

\paragraph{Proof of Proposition~\ref{prop:bingham}.}
Write $E_\eps(v)=\frac\mu2\norm{\nabla v}^2+G_\eps(v)$, where
$G_\eps(v)=\tau_y\int_\Om\rho_\eps(\nabla v)\dd x-\langle f,v\rangle$ is convex and
Lipschitz continuous on $H_0^1(\Om)$. Hence $E_\eps$ is continuous, coercive,
and strictly convex, and it has a unique minimizer $u_\eps$. For a minimizer
$u$ of $E_\eps$, any $v$, $d=v-u$, and $t\in(0,1)$, convexity of $G_\eps$ gives
\[
 0\le\frac{E_\eps(u+td)-E_\eps(u)}t\le\mu(\nabla u,\nabla d)
 +\frac{t\mu}2\norm{\nabla d}^2+G_\eps(v)-G_\eps(u),
\]
and letting $t\to0$ shows
$E_\eps(v)-E_\eps(u)=\mu(\nabla u,\nabla d)+\frac\mu2\norm{\nabla d}^2+G_\eps(v)-G_\eps(u)\ge\frac\mu2\norm{\nabla d}^2$.
The energy comparison \eqref{eq:bingham_energy_path} follows pointwise from
Lemma~\ref{lem:smoothing}(c). For the path estimate let $e=u_\eps-u_\eta$ and
$H=E_\eps-E_\eta$, which takes values in $[0,\tau_y\abs\Om(\eta-\eps)]$.
Adding $E_\eta(u_\eps)-E_\eta(u_\eta)\ge\frac\mu2\norm{\nabla e}^2$ and
$E_\eps(u_\eta)-E_\eps(u_\eps)\ge\frac\mu2\norm{\nabla e}^2$ gives
$\mu\norm{\nabla e}^2\le H(u_\eta)-H(u_\eps)\le\tau_y\abs\Om(\eta-\eps)$,
which is \eqref{eq:bingham_path}.

\section{Experimental settings}
\label{app:details}

Table~\ref{tab:config} summarizes the settings of the experiments of
Section~\ref{sec:results}. All networks are implemented in PyTorch. The
near-resonant runs of seed $1234$ and the Bingham runs on the square, the
L-shaped duct, and the annulus used a single NVIDIA GeForce RTX 5070 Ti
Laptop GPU (12\,GB). The runs with the second manufactured solution used an
NVIDIA GeForce RTX 5060 GPU. All other runs used an Intel Core Ultra 9 285H CPU with two to four
threads.

\begin{table}[htbp]
\centering\footnotesize
\caption{Configurations of the experiments of Section~\ref{sec:results}.
Width $\times$ depth refers to hidden layers.}
\label{tab:config}
\setlength{\tabcolsep}{4pt}
\begin{tabular}{*{5}{>{\raggedright\arraybackslash}p{0.17\textwidth}}}
\toprule
experiment & network, precision & samples & updates & seeds, time per run\\
\midrule
reaction & tanh $64\times4$, float64 & $768$ per batch from a pool of $2{,}048$, importance-weighted & $10^4$ at $\eps_0$, adaptive path, $2\times10^4$ at $\eps_\star$; direct: same total & 4 at $\delta=0.05$ and $0.002$, 1 at $\delta=0.01$ and $0.005$; GPU: $1.2$--$4.7\times10^3$\,s\\
reaction, second solution & tanh $64\times4$, float64 & $4{,}096$ fixed uniform points & $30\times2{,}500$ Adam & 5; GPU\\
Bingham, disk & tanh $48\times4$, float64 & fixed Gauss rule, $3{,}072$ points & $6\times1{,}200$ Adam for each $\eps_\star$ & 3 per $\eps_\star$; CPU: $33$\,s\\
Bingham, square & tanh $48\times4$ & fixed $48\times48$ Gauss rule & $2{,}000+4\times1{,}200$ Adam, $300$ L-BFGS & 1; $51$\,s\\
Bingham, L-shaped duct & tanh $48\times4$, float64 & fixed Gauss rule, $3{,}072$ points & $6\times1{,}200$ Adam & 3; $77$--$79$\,s\\
Bingham, annulus & tanh $64\times4$, float64 & $8{,}192$ shifted Sobol points per update & $6\times300+3{,}000+2{,}500$ Adam & 1; $156$\,s\\
HJB, 1D & tanh $48\times3$, float32 & $512$ uniform per update & $3{,}000+24\times250+4{,}000$ Adam & 5 per initial state; $60$--$76$\,s\\
HJB, 6D & tanh $64\times3$, float64 & $1{,}024$ uniform per update & $3{,}000+24\times250+4{,}000$ Adam & 5; $159$--$211$\,s\\
\bottomrule
\end{tabular}
\end{table}

\subsection{Tangent predictor}
\label{app:predictor}

Let $R(\theta,\eps)\in\R^m$ collect sampled residuals and $D_\theta R$ its
Jacobian. Along an exact path, $D_\theta R\,\dot\theta+\partial_\eps R=0$.
Since the network is overparameterized, we use the damped minimum-norm tangent
\begin{equation}
 z=-(D_\theta R)^\top\bigl(D_\theta R\,(D_\theta R)^\top+\lambda_{\mathrm p}I\bigr)^{-1}\partial_\eps R,\qquad\lambda_{\mathrm p}>0,
 \label{eq:predictor}
\end{equation}
and always correct after the predicted step. Only the reaction runs use the
predictor. The Bingham and HJB runs use the corrector alone.

\subsection{Near-resonant reaction}
\label{app:near_details}

\paragraph{Smoothing error.}
Figure~\ref{fig:near_bias} and the values of $\lambda_{\min}$ and of the
smoothing error in Section~\ref{sec:near} are computed without networks, with
the five-point scheme on a $255\times255$ grid. The coefficient $\kappa$ is set
so that the discrete spectral gap equals $\delta\pi^2$, and the right-hand
side so that the grid function $u_0$ solves the nonsmooth discrete problem.
The smoothed problems are solved by a damped Newton method.

\paragraph{Training.}
The trial function is $u_\theta=x(1-x)y(1-y)N_\theta$. The loss is the
normalized strong residual of the smoothed equation on batches of $768$ points
drawn from a uniform pool of $2{,}048$ candidates. Points with a large
residual and points near the interface are drawn more often, and the loss is
reweighted accordingly. Continuation takes $10^4$ updates at $\eps_0=0.2$,
follows the path to $\eps_\star=10^{-6}$ with Algorithm~\ref{alg:homotopy} in
about $200$ logarithmic steps, and ends with $2\times10^4$ updates at
$\eps_\star$. A level is accepted if the residual loss on $512$ fresh points
decreases; otherwise the step is halved. Each level receives $100$ to $500$
Adam updates, with a learning rate that decreases from $10^{-3}$ to
$3\times10^{-5}$ along the path. Direct training uses $\eps_\star$ throughout,
with the same number of updates as the continuation run of the same seed and a
cosine learning rate from $3\times10^{-4}$ to $3\times10^{-5}$. Both methods
start from the same network. The $23$ networks with $\delta\le0.01$ in
Section~\ref{sec:near} also include a second run of seed $1234$ at
$\delta=0.002$ and two variants of direct training at this gap: one with the
learning-rate sequence of the continuation run, and one that follows
continuation for its first accepted level and then switches to $\eps_\star$.

\paragraph{Evaluation.}
The references $u_{\eps_\star}$ are sine--Galerkin solutions with $160$ modes
per direction. Norms use Gauss--Legendre quadrature of order $192$, and the
$\IoU$ a cell-centred $513\times513$ grid. With $e=u_\theta-u_{\eps_\star}$
and the residual $r_\theta$, the share of the error in the fundamental mode is
$\langle e,\phi_{11}\rangle^2/(\norm{\phi_{11}}^2\norm{e}^2)$, and the
effective eigenvalue is
$\langle r_\theta,\phi_{11}\rangle/\langle e,\phi_{11}\rangle$.

\paragraph{Second manufactured solution.}
Here $u_0=3\,x(1-x)\,y(1-y)\,g$ with
\[
 g(x,y)=0.82\,\exp\Bigl(-\frac{(y-c(x))^2}{w(x)^2}\Bigr)+0.70\,G_1(x,y)-0.28\,G_2(x,y)-0.58,
\]
\[
 c(x)=0.50+0.12\sin(2\pi x-0.35)+0.03\sin(4\pi x+0.6),
 \qquad
 w(x)=0.090+0.020\sin^2(2\pi x+0.4).
\]
Here
$G_k=\exp\bigl(-\tfrac12(\xi_k^2/a_k^2+\eta_k^2/b_k^2)\bigr)$, where
$(\xi_k,\eta_k)$ are the coordinates of $(x,y)$ in the frame centred at
$(x_k,y_k)$ and rotated by the angle $\theta_k$, with
$(x_1,y_1,a_1,b_1,\theta_1)=(0.70,0.34,0.12,0.075,0.75)$ and
$(x_2,y_2,a_2,b_2,\theta_2)=(0.48,0.54,0.16,0.11,-0.35)$.
The network and the trial function are as above. The loss is the mean squared
residual on $4{,}096$ fixed uniform points. Continuation uses $30$ levels of
$\eps$ from $0.2$ to $10^{-6}$ with $2{,}500$ Adam updates each. The learning
rate is $2\times10^{-4}$ at the first level and at most $3\times10^{-5}$
afterwards. The five runs use the seeds $0$ to $4$ for the initial network,
and Figure~\ref{fig:path} shows seed $1$.

\subsection{Bingham flow}
\label{app:bingham_2d}

\paragraph{Disk.}
The minimizer of $E_\eps$ is radial, and its shear rate
$\gamma_\eps(r)=\abs{\nabla u_\eps}$ is the nonnegative root of
\[
    \mu\gamma+\frac{\tau_y\gamma}{\sqrt{\gamma^2+\eps^2}}=\frac{fr}{2}.
\]
It is computed by bisection, and $u_\eps(r)=\int_r^1\gamma_\eps(s)\dd s$. The
loss is $E_\eps(u_\theta)/\abs{\Om}$ on a fixed rule of $3{,}072$ points. For
each seed the network is first trained for $1{,}200$ updates at
$\eps_0=0.1$. Each target $\eps_\star$ is then reached through five geometric
levels of $1{,}200$ updates. Every level starts a new Adam optimizer with a
cosine learning rate from $3\times10^{-3}$ to $2\times10^{-4}$. The seeds are
$20260803$, $20260829$, and $20260830$. The targets, the seeds, the two
thresholds, and the network of Figure~\ref{fig:disk}(a) (seed $20260803$,
$\eps_\star=2\times10^{-4}$) were fixed before training.

Norms and energies are integrated with a Gauss rule of $241{,}664$ points that
is independent of the training points, and set measures use $2^{21}$ Sobol
points. The gradient errors in Table~\ref{tab:disk} are $L^2(\Om)$ norms, and
the plug errors are $100\,D/0.09$. The shear-rate error is
$e_g=\norm{\abs{\nabla u_\theta}-\abs{\nabla u_0}}_{L^2(\Om)}$, and the energy
excess is $\delta_\eps=E_\eps(u_\theta)-E_\eps(u_\eps)$.
Figure~\ref{fig:disk}(a) shows the mean and the range of
$\abs{\nabla u_\theta}$ over $720$ angles.

\paragraph{Other cross-sections.}
The references are $P_1$ finite-element minimizers of $E_\eps$, computed by
damped Newton iterations. The square uses $256$ elements per direction and
the annulus $1024\times128$ elements. On the L-shaped duct, a mesh with $512$
intervals per direction is refined toward the re-entrant corner, down to a
spacing of $4.9\times10^{-4}$.

On the square, training uses five levels from $\eps=10^{-1}$ to
$2\times10^{-4}$ and $300$ final L-BFGS iterations, with seed $1234$. On the
annulus, training uses six levels of $300$ Adam updates and two further
stages of $3{,}000$ and $2{,}500$ updates at $\eps_\star$. The L-shaped entry of
Table~\ref{tab:geometries} is the run of seed $20260803$ of the comparison
below. These are single runs, and their training lengths were not all fixed in
advance.

\paragraph{L-shaped duct, continuation and direct training.}
Continuation uses the levels
$\eps=10^{-1}$, ${2\times10^{-2}}$, ${4\times10^{-3}}$, $10^{-3}$, ${5\times10^{-4}}$, ${2\times10^{-4}}$
with $1{,}200$ Adam updates each. Every level starts a new Adam optimizer
with a cosine learning rate from $3\times10^{-3}$ to $2\times10^{-4}$. Direct
training at $\eps_\star$ uses either the same six blocks or a single cosine
schedule over all $7{,}200$ updates. The seeds are $20260803$, $20260829$,
and $20260830$, and all methods share the initial network of each seed.

\subsection{Bang--bang HJB control}
\label{app:hjb_details}

\paragraph{One dimension.}
The trial function is
\[
 V_\theta(z)=V_{\mathrm{exact}}(2)+\bigl(1-(z/2)^2\bigr)E_\theta(z),
 \qquad
 E_\theta(z)=\tfrac12\bigl(N_\theta(z/2)+N_\theta(-z/2)\bigr),
\]
which satisfies $V_\theta'(0)=0$ and the Dirichlet condition exactly. The loss
is the mean squared residual on $512$ uniform points redrawn at each update.
Training uses Adam with learning rate $10^{-3}$. Continuation takes $3{,}000$
updates at $\eps_0=0.5$, $24$ geometric levels of $250$ updates down to
$\eps_\star=10^{-3}$, and $4{,}000$ final updates. The two direct methods take
$13{,}000$ updates. The seeds are $2309$, $2718$, $3141$, $4242$, and $5353$.

The three initial states use Xavier-normal weights with zero biases, with
random biases, or with random biases and a zero output layer. The first and
the third give $V_\theta'\equiv0$. Errors are measured against a
finite-difference solution of the smoothed problem on $8{,}000$ intervals.
Figure~\ref{fig:hjb_traj} shows pointwise medians over the five runs with
random biases. The sensitivity quoted in Section~\ref{sec:hjb} is the median
of $\phi_\eps'(V_\theta'-1)$ over $\{z>z_*\}$ for the initial networks.

\paragraph{Six dimensions.}
The equation on the box with $\partial_iV=0$ on $\{z_i=0\}$ has solutions
other than $V$. With $\omega=\sqrt{2r}$ and $p_i=h_i/r$, the functions
\[
    W(z)=\sum_{i=1}^{6}
    \Bigl(a_i\cosh(\omega z_i)-\frac{p_i}{\omega}\sinh(\omega z_i)+p_iz_i\Bigr)
\]
satisfy the nonsmoothed equation with every control inactive whenever
$a_1\le13.96$ and $a_i\le13.60$ for $i\ge2$. The exact solution has
$V_1(0)=14.00$ and $V_i(0)=13.63$.

The trial function is
$V_\theta(z)=5\,N_\theta\bigl((z_1/2)^2,\dots,(z_6/2)^2\bigr)$, so that
$\partial_iV_\theta=0$ on $\{z_i=0\}$. The output layer starts from zero
weights and a constant bias, so every control is inactive at initialization.
The loss is the mean squared residual on $1{,}024$ uniform points redrawn at
each update. The optimizer and the schedule are those of the one-dimensional
benchmark.

Table~\ref{tab:hjb6} is evaluated on $20{,}000$ uniform test points. The
policy error is the fraction of states and controls at which the recovered
on--off decision differs from the exact one. In the runs with data on the
outer faces, the mean squared difference between $V_\theta$ and the exact
solution on these faces is added to the loss. The policy error is then
$0.0070\pm0.0015$ for direct training and $0.020\pm0.007$ for continuation.

\end{document}